\documentclass[11pt]{article}
\usepackage[a4paper,margin=1in]{geometry}
\usepackage[T1]{fontenc}
\usepackage{lmodern}
\usepackage{amsmath,amssymb,amsthm,booktabs,hyperref}
\usepackage{microtype,placeins}
\usepackage{mathdraw}
\hypersetup{colorlinks=true,linkcolor=blue,citecolor=blue,urlcolor=blue,pdftitle={Seidel Switching of Connected Antiregular Graphs: Exact Dynamics and Self-Switches},pdfauthor={Severino V. Gervacio}}
\newtheorem{theorem}{Theorem}[section]
\newtheorem{lemma}[theorem]{Lemma}
\newtheorem{corollary}[theorem]{Corollary}
\newtheorem{proposition}[theorem]{Proposition}
\newtheorem{remark}[theorem]{Remark}

\title{Seidel Switching of Connected Antiregular Graphs:\\ Exact Dynamics and Self-Switches}
\author{Severino V.~Gervacio\\[2pt]
\small Department of Mathematics and Statistics, College of Science\\
\small De La Salle University, 0922 Manila, Philippines\\
\small \texttt{severino.gervacio@dlsu.edu.ph}}
\date{26 December 2026}
\begin{document}
\maketitle
\begin{abstract}
Seidel switching with respect to a vertex set $S$ complements the adjacencies between $S$ and its complement. If the switched graph is isomorphic to the original graph, $S$ is a self-switch. Although switching with a fixed set is an involution, selecting the set anew at every step may give very different dynamics. We study the iteration starting at the connected antiregular graph $A_n$ of order $n$, in which the switching set consists of all vertices of degree $\lfloor n/2\rfloor$ in the current graph. For even $n\ge4$, the iteration is governed by a binary counter and has exact labeled period $2^{\lceil n/4\rceil}$. We also determine the exact period up to isomorphism. For odd $n\ge3$, the iteration instead reaches a fixed graph in linear time; we determine its exact stabilization time and an explicit cumulative switching set yielding that graph. In addition, we classify all self-switches of $A_n$: up to complementation of the set, there is one nontrivial self-switch for even $n\ge4$ and three for odd $n\ge5$. The number of distinct degrees along the odd-order orbit is determined explicitly. We also characterize exactly the Hamiltonian and Eulerian iterates. In particular, for odd $n\ge9$ every positive iterate is Hamiltonian, and for odd $n\ge7$ the first Eulerian iterate occurs after $\lceil n/4\rceil$ switches, whereas no Eulerian iterate occurs in even order.
\end{abstract}
\section{Introduction}
Seidel switching is a natural operation for transforming a graph without changing its vertex set. A switching class records the graphs obtainable from one another by switching, but does not specify the successive graphs obtained when the switching set is determined by the current graph. Such a rule raises a different question: how long can the iteration continue before a graph recurs, and what determines whether it returns to its initial state or reaches a fixed graph? We answer these questions exactly for a family whose vertex degrees determine a particularly natural selection rule.

A finite simple graph $G$ of order $n\ge2$ is said to be \emph{antiregular} if it has exactly $n-1$ distinct vertex degrees, that is,
\[
 \bigl|\{d_G(v):v\in V(G)\}\bigr|=n-1,
\]
where $d_G(v)$ denotes the degree of vertex $v$ in $G$. Write $\nu(G)=|\{d_G(v):v\in V(G)\}|$ for the number of distinct vertex degrees of $G$. The value $n-1$ is the largest possible number of distinct degrees, since a simple graph of order $n$ cannot contain both a vertex of degree $0$ and a vertex of degree $n-1$. For every $n\ge2$, there are, up to isomorphism, exactly two antiregular graphs of order $n$, one connected and one disconnected \cite{Ali2020}. We denote the connected one by $A_n$.

\begin{figure}[!htbp]
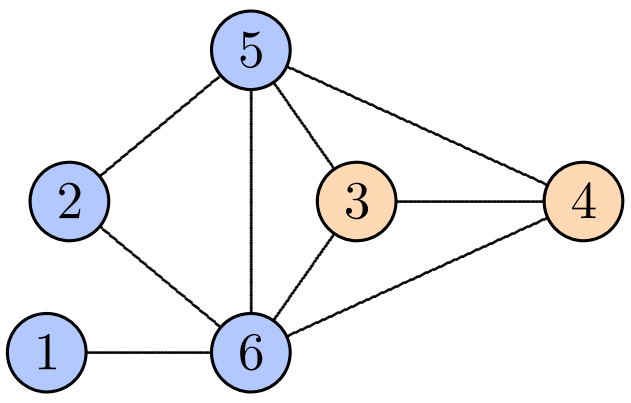

\centering
\setlength{\abovedisplayskip}{3pt}\setlength{\belowdisplayskip}{3pt}%
\setlength{\abovedisplayshortskip}{3pt}\setlength{\belowdisplayshortskip}{3pt}%
\[
\pic
\SetUnits[cm](1,1,1)
\VertexRadius 7.5pt
\PlotSize 3
\PlotColor{black}
\Edge(-1.35,0)(0,0)
\Edge(-1.2,1)(0,2)
\Edge(-1.2,1)(0,0)
\Edge(0.7,1)(2.2,1)
\Edge(0.7,1)(0,2)
\Edge(0.7,1)(0,0)
\Edge(2.2,1)(0,2)
\Edge(2.2,1)(0,0)
\Edge(0,2)(0,0)
\ColoredVertex{blue}
\Vertex(-1.35,0) (-1.2,1) (0,2) (0,0)
\ColoredVertex{orange}
\Vertex(0.7,1) (2.2,1)
\Align[c](\small 1)(-1.35,0)
\Align[c](\small 2)(-1.2,1)
\Align[c](\small 3)(0.7,1)
\Align[c](\small 4)(2.2,1)
\Align[c](\small 5)(0,2)
\Align[c](\small 6)(0,0)
\cip
\]
\caption{The connected antiregular graph $A_6$. Vertices $3$ and $4$ (in orange) both have degree $3$.}
\label{fig:A6}
\end{figure}

For example, Figure~\ref{fig:A6} shows the connected antiregular graph $A_6$. The degrees of vertices $1,2,\ldots,6$ are $1,2,3,3,4,5$, respectively. Thus $A_6$ has exactly five distinct vertex degrees, and vertices $3$ and $4$ have the repeated degree.

Antiregular graphs form a family of threshold graphs \cite{Ali2020,MahadevPeled1995}. Their extremal degree structure has given rise to a substantial literature; see the survey of Ali \cite{Ali2020}. Sciriha and Farrugia \cite{ScirihaFarrugia2011}, for example, relate the spectra of threshold graphs to those of their underlying antiregular graphs. We consider a different aspect of the degree structure: its effect on the iteration of a degree-selected Seidel switch.

\begin{samepage}
Let $G$ be a finite simple graph and $S\subseteq V(G)$. The \emph{Seidel switch} of $G$ with respect to $S$, denoted by $G^S$, is obtained as follows: for each $u\in S$ and $v\in V(G)\setminus S$, delete the edge $uv$ if it is present and insert it otherwise. All adjacencies between two vertices in $S$, or between two vertices in $V(G)\setminus S$, remain unchanged \cite{Seidel1976}. Switching with respect to $S$ or its complement gives the same graph. Also, switching twice with respect to $S$ gives back $G$.\par
\end{samepage}

A set $S$ is called a \emph{self-switch} of $G$ if $G^S\cong G$; this is also called an identity Seidel switch \cite{Gervacio2026}. The sets $\varnothing$ and $V(G)$ are trivial self-switches of every graph. A nontrivial self-switch need not return the original labeled graph, but it preserves its isomorphism class. Necessary conditions for identity switches and constructions of such switches are studied in \cite{Gervacio2026}. Here we seek a complete classification, allowing arbitrary vertex subsets of $A_n$.

Other work on Seidel switching investigates graph classes closed under switching \cite{Antony2024}, the existence of representatives of a switching class with prescribed degree properties \cite{Jelinkova2011}, and the complexity of switching to a graph with few edges \cite{Jelinek2026}. In contrast to these questions about possible switched graphs, we prescribe a deterministic selection rule and determine the resulting orbit.

A distinctive property of a connected antiregular graph of order $n$ is that exactly two vertices have the same degree, their common degree being $\lfloor n/2\rfloor$. This property motivates us to choose these two vertices as the initial switching set. Since the resulting graph need not be antiregular, at each subsequent step we select all vertices of that same degree in the current graph. The rule is thus defined on all graphs of the given order.

There is an additional reason to examine this degree. As follows from the canonical adjacency relation \eqref{eq:adj}, the two vertices of repeated degree $m$ are adjacent in $A_{2m}$ but nonadjacent in $A_{2m+1}$. For $n=2m$, each is adjacent to $m-1$ of the $2m-2$ vertices outside the pair. Switching the pair preserves its internal edge and leaves each of its vertices with degree $1+(2m-2)-(m-1)=m$. For $n=2m+1$, each has $m$ neighbors among the $2m-1$ vertices outside the pair and no edge within the pair. After switching, each has degree $(2m-1)-m=m-1$. Thus both vertices remain in the selected degree class after the first switch in even order, whereas neither does in odd order. This first-step distinction suggests why the parity of $n$ is important in the subsequent dynamics.

The interest in this switching rule lies not merely in the distinctive role of the repeated degree in an antiregular graph, but also in the question of how this degree structure influences the dynamics of successive Seidel switches. As we shall show, this simple degree-based rule gives rise to two sharply contrasting behaviors, depending on the parity of the order of the graph: exponential periodicity in even order and stabilization in linear time in odd order.

This is a dynamic Seidel switching operator in the framework of Gervacio and Detablan \cite{GervacioDetablan2026}, who study selection by congruence classes of the vertex degrees. Their single modular rule $T_{2,4}$ yields arbitrarily long periods on paths, for which a polynomial divisibility criterion determines the period on a specified infinite subfamily. Our rule is instead chosen as a function of the order $n$, and we obtain closed formulas valid for every $A_n$.

Write $R$ for our rule. For even $n\ge4$ the orbit of $A_n$ is periodic from the start (Theorems~\ref{thm:labeled} and~\ref{thm:iso}), and its exact periods on the fixed vertex set and up to isomorphism are, respectively,
\[
 p_{\mathrm{lab}}(A_n)=2^{\lceil n/4\rceil},
 \qquad p_{\cong}(A_n)=2^{\lfloor n/4\rfloor}\quad(n\ge6).
\]
For $n=4$ the period up to isomorphism is one. The proof exhibits a binary counter on the switching states, rather than relying on enumeration of successive graphs. For odd $n\ge3$ there is no return to the initial graph after a positive number of iterations. Instead, by Theorem~\ref{thm:stop}, the first fixed graph occurs at time
\[
 \mu(A_n)=
 \begin{cases}
 (n+1)/4,&n\equiv3\pmod4,\\
 (n+7)/4,&n\equiv5\pmod8,\\
 (n+11)/4,&n\equiv1\pmod8.
 \end{cases}
\]
We determine the cumulative switch yielding the terminal graph as well. The small graph $A_2$ is fixed. All iterates remain in the switching class of $A_n$, yet the parity of the order determines whether the orbit is an exponentially long cycle or a short progression to a fixed graph.

We also determine all self-switches of the connected antiregular graph in Section~\ref{sec:all-self}. This is a classification for all switching sets, distinct from the question of which sets occur in the prescribed iteration. Sections~\ref{sec:even-dynamics} and~\ref{sec:odd-dynamics} establish the even- and odd-order dynamics, respectively. In odd order we also determine the entire sequence of numbers of distinct degrees: the sequence decreases strictly to a fixed graph when $n\equiv3\pmod4$, whereas for $n\equiv1\pmod4$ and $n\ge9$ there is a later increase. In Section~\ref{sec:ham-euler} we determine precisely when the iterates are Hamiltonian or Eulerian. In even order the Hamiltonian iterates are exactly the non-antiregular ones; in odd order $n\ge9$, every positive iterate is Hamiltonian. The parity of the order also determines whether an Eulerian iterate can occur.

\FloatBarrier
\section{Preliminaries}
All graphs considered in this paper are finite and simple.

We use the canonical labeling $V(A_n)=\{1,\ldots,n\}$ with
\begin{equation}\label{eq:adj}
 ij\in E(A_n)\quad\Longleftrightarrow\quad i\ne j\text{ and }i+j\ge n+1.
\end{equation}
Directly from \eqref{eq:adj},
\begin{equation}\label{eq:initial-degrees}
 d_{A_n}(i)=\begin{cases}
 i,&1\le i\le\lfloor n/2\rfloor,\\
 i-1,&\lfloor n/2\rfloor<i\le n.
 \end{cases}
\end{equation}
Thus the repeated degree is $\lfloor n/2\rfloor$, attained at the two vertices $\lfloor n/2\rfloor$ and $\lfloor n/2\rfloor+1$.

Using the notation $G^S$ introduced above, we distinguish a vertex selector from a graph operator by writing
\[
 D_k(G)=\{v\in V(G):d_G(v)=k\},\qquad T_k(G)=G^{D_k(G)}.
\]
Here $k$ is fixed during iteration, but $D_k(G)$ is recomputed in the current graph. In particular, define
\[
 R(G)=T_{\lfloor n/2\rfloor}(G),\qquad n=|V(G)|.
\]
This operator initially switches the two vertices of repeated degree. At subsequent steps, it selects all vertices of the same fixed degree $\lfloor n/2\rfloor$ in the current graph; the selected class may change in size or become empty. The operator is defined on all simple graphs of the given order, so iteration continues even when a graph ceases to be antiregular. For fixed order $n\ge2$, the operator $R$ is the modular switching rule $T_{\lfloor n/2\rfloor,n}$ of \cite{GervacioDetablan2026}, since every vertex degree lies between $0$ and $n-1$.

\begin{samepage}
\begin{lemma}[Uniqueness from the degree sequence]\label{lem:unique}
Any simple graph with the degree multiset in \eqref{eq:initial-degrees} is isomorphic to $A_n$.
\end{lemma}
\begin{proof}
For $n=2,3$ this follows by inspection. For $n\ge4$, the degree-$n-1$ vertex is unique, and the degree-one vertex is adjacent only to it. Delete these two vertices. Every remaining degree decreases by one, giving exactly the degree multiset of $A_{n-2}$. Induction determines the remaining graph uniquely. Restoring a universal vertex and its pendant neighbor is also unique up to isomorphism.
\end{proof}
\end{samepage}

For $S,T\subseteq V(G)$, the following switching identities will be used:
\[
 (G^S)^T=G^{S\triangle T},\qquad G^S=G^{V(G)\setminus S}.
\]
For a finite deterministic graph orbit $G_t=T_k^t(G)$, its labeled preperiod is the least $\mu\ge0$ for which some $\lambda\ge1$ satisfies $G_{\mu+\lambda}=G_\mu$; the least such $\lambda$ is its eventual labeled period. If $\mu=0$, the starting graph is periodic. The analogous definitions using isomorphism give the orbit on isomorphism classes, since $T_k$ commutes with graph isomorphisms. A graph that reaches a fixed point has eventual period one, but need not return to its starting graph. The labeled preperiod and the preperiod up to isomorphism are equal, and the period up to isomorphism divides the labeled period, by \cite[Proposition 2.3]{GervacioDetablan2026}.

\section{Self-switches of connected antiregular graphs}\label{sec:all-self}
The classification in this section concerns arbitrary switching subsets, rather than only degree classes. We write $[r]=\{1,\ldots,r\}$.

\begin{lemma}[A universal vertex and a leaf]\label{lem:universal}
Suppose $n\ge4$ and $A_n^S\cong A_n$. Choose a universal vertex $u$ in $A_n^S$ and replace $S$ by its complement if necessary so that $u\notin S$. Then
\[
 S=V(A_n)\setminus\bigl(N_{A_n}(u)\cup\{u\}\bigr).
\]
Moreover, $u\in\{1,n\}$, except that for $n=2m+1$ the two further possibilities $u=m,m+1$ can occur.
\end{lemma}
\begin{proof}
The formula for $S$ is forced by making $u$ adjacent to every other vertex. Let $v$ be the degree-one vertex of $A_n^S$, necessarily adjacent to $u$. Write $a_{ij}$ for the original adjacency indicator. For $w\notin\{u,v\}$ the switched adjacency between $v$ and $w$ is
\[
 a_{vw}\oplus a_{uv}\oplus a_{uw}.
\]
It must be zero. If $a_{uv}=0$, vertices $u,v$ have identical open neighborhoods in $A_n$. Hence they have equal degrees; by \eqref{eq:initial-degrees} they must be the central pair. This pair is nonadjacent exactly in odd order.

If $a_{uv}=1$, the adjacency indicators $a_{uw}$ and $a_{vw}$ must be complementary for every other $w$. The original universal vertex $n$ would be a common neighbor if neither endpoint were $n$. Thus one endpoint is $n$. The other endpoint must then have no neighbor except $n$, so it is vertex $1$, which is the unique degree-one vertex for $n\ge4$.
\end{proof}

\begin{theorem}[Complete self-switch classification]\label{thm:all-self}
For $n=2m\ge4$, all self-switches of $A_n$, up to complementation of the switching set, are
\[
 \varnothing,\qquad \{1,n\}.
\]
For $n=2m+1\ge5$, all self-switches, up to complementation, are
\[
 \varnothing,\qquad \{1,n\},\qquad [m],\qquad [m-1]\cup\{m+1\}.
\]
These representatives are distinct modulo complementation. Thus the numbers of actual subsets are four and eight, respectively.
\end{theorem}
\begin{proof}
Lemma~\ref{lem:universal} leaves only the displayed candidates: the normalized nonneighbor sets for $u=n,1,m+1,m$ are, respectively,
\[
 \varnothing,\quad V\setminus\{1,n\},\quad [m],\quad [m-1]\cup\{m+1\},
\]
where the last two apply only in odd order.

The empty switch is trivial. Switching $\{1,n\}$ is realized by interchanging vertices $1$ and $n$: the edge $1n$ is retained and their adjacencies to every other vertex are interchanged.

For $n=2m+1$, switch $[m]$. A selected vertex $i\le m$ has new degree $m+1-i$. Vertex $m+1$ has new degree $2m$. For $i=m+1+r$, $1\le r\le m$, exactly $r$ of its neighbors were selected, so its new degree is
\[
 (m+r)+m-2r=2m-r.
\]
The resulting degree multiset is $1,2,\ldots,m,m,\ldots,2m$, which is that of $A_{2m+1}$. Lemma~\ref{lem:unique} proves isomorphism. Finally, interchanging the nonadjacent twins $m,m+1$ is an automorphism of the original graph, and carries $[m]$ to $[m-1]\cup\{m+1\}$, proving the remaining case.
\end{proof}

\begin{remark}[Small orders and a canonical example]
For $A_2=K_2$, only $\varnothing,V$ are self-switches. For $A_3$, the representatives modulo complementation are $\varnothing,\{1\},\{2\}$, as direct inspection of the three-vertex path shows. Thus the odd-order count above is not asserted at $n=3$. For $A_{11}$ the nontrivial representatives are precisely
\[
 \{1,11\},\quad\{1,2,3,4,5\},\quad\{1,2,3,4,6\}.
\]
The statement is tied to the canonical labeling \eqref{eq:adj}.
\end{remark}

\subsection{Degree classes that give self-switches}\label{sec:self}
\begin{theorem}\label{thm:degree-self}
Let $n\ge3$ and $1\le k\le n-1$. Then
\[
 T_k(A_n)\cong A_n\quad\Longleftrightarrow\quad (n,k)=(4,2).
\]
Every integer $k$ outside $\{1,\ldots,n-1\}$ gives the trivial empty switching set. For $n=2$, every $k$ gives a trivial switch, since $D_1(A_2)=V(A_2)$ and the other degree classes are empty.
\end{theorem}
\begin{proof}
For any switching set $S$ of size $s$, if $c$ edges join $S$ to its complement, the edge-count identity in \cite[Lemma 2.4]{GervacioDetablan2026} gives
\begin{equation}\label{eq:edge-change}
 |E(G^S)|-|E(G)|=s(n-s)-2c.
\end{equation}
Except for the repeated degree, each degree class of $A_n$ consists of one vertex. For a singleton of degree $k$, \eqref{eq:edge-change} is $n-1-2k$. It can vanish only when $n$ is odd and $k=(n-1)/2$, which is the repeated degree rather than a singleton class.

For $n=2m+1$, the repeated-degree class is $\{m,m+1\}$. Its vertices are nonadjacent and have total cut size $2m$. Formula \eqref{eq:edge-change} gives an edge change of $-2$, excluding a self-switch.

For $n=2m$, the repeated-degree class is $\{m,m+1\}$, whose vertices are adjacent. When $m\ge3$, the degree calculation in Theorem~\ref{thm:even} shows that switching produces at least four vertices of degree $m$, whereas $A_{2m}$ has exactly two. Thus a self-switch is impossible. When $m=2$, switching $\{2,3\}$ in $A_4$ is realized by interchanging vertices $1$ and $4$, and hence gives an isomorphic graph.
\end{proof}

\section{The even-order dynamics}\label{sec:even-dynamics}
\begin{theorem}[Even order]\label{thm:even}
Let $n=2m$ with $m\ge2$, and put $H=R(A_n)$. Then
\[
 d_H(i)=\begin{cases}
 i+2,&1\le i\le m-1,\\
 m,&i=m,m+1,\\
 i-3,&m+2\le i\le2m.
 \end{cases}
\]
For $m\ge3$, $H$ is not antiregular. For $m=2$, $H\cong A_4$.
\end{theorem}
\begin{proof}
The switching set is $\{m,m+1\}$, whose two vertices are adjacent. Lower-indexed vertices gain two neighbors and higher-indexed vertices lose two. Each selected vertex retains their mutual edge and has $m-1$ neighbors outside the selected pair, which become $(2m-2)-(m-1)=m-1$ neighbors after switching; its degree remains $m$. For $m\ge3$, the four distinct vertices $m-2,m,m+1,m+3$ have degree $m$. Thus $H$ is not antiregular. The $m=2$ case follows from the degree sequence $(1,2,2,3)$ and uniqueness of the connected antiregular graph, or directly from the edges.
\end{proof}

Fix $n=2m$. Partition the vertices into complementary-index pairs
\[
 P_j=\{j,2m+1-j\},\qquad 1\le j\le m.
\]
For a binary vector $x=(x_1,\ldots,x_m)\in\{0,1\}^m$, let $S(x)=\bigcup_{x_j=1}P_j$ and $G_x=A_{2m}^{S(x)}$. Switching with $S(x)$ or its complement produces the same graph.

Here $\oplus$ denotes addition modulo two. In particular, $x_j\oplus x_k=1$ exactly when the bits differ.

\begin{lemma}[Degree formula]\label{lem:degree}
For $1\le j\le m$,
\begin{equation}\label{eq:degree}
 d_{G_x}(j)=j+2\sum_{k=j+1}^m(x_j\oplus x_k),\qquad
 d_{G_x}(2m+1-j)=2m-d_{G_x}(j),
\end{equation}
where $\oplus$ denotes addition modulo two. In particular, $T_m$ switches a union of the pairs $P_j$.
\end{lemma}
\begin{proof}
The edge joining the two members of $P_j$ is always present. For $k<j$, vertex $j$ has exactly one neighbor in $P_k$, and switching the whole pair preserves that number. For $k>j$, vertex $j$ has no neighbors in $P_k$ initially; it gains both members exactly when $x_j\ne x_k$. This gives the first formula. The other member of $P_j$ has one neighbor in each earlier pair and two neighbors in each later pair initially, so the two degrees sum to $2m$. Consequently both vertices of a pair have degree $m$ simultaneously.
\end{proof}

\begin{lemma}[Binary counter]\label{lem:counter}
Set $q=\lceil m/2\rceil$. Along the orbit of $A_{2m}$, only the coordinates
\[
 b_r=x_{m-2r},\qquad 0\le r<q,
\]
can change. Their update rule is
\begin{equation}\label{eq:counter}
 b_r' = b_r\oplus\prod_{s=0}^{r-1}b_s,
\end{equation}
where the empty product equals $1$. Hence the successive vectors $b$ count in binary, with $b_0$ the least significant bit.
\end{lemma}
\begin{proof}
Equation \eqref{eq:degree} implies $d_{G_x}(j)\equiv j\pmod2$, so only indices $j\equiv m\pmod2$ can have degree $m$. All other coordinates stay zero. Put $j=m-2r$ and let $a=\sum_{s<r}b_s$. Among the $2r$ indices greater than $j$, exactly $r$ have the opposite parity to $m$ and are inactive, and the other $r$ correspond to $b_0,\ldots,b_{r-1}$. If $b_r=0$, the sum in \eqref{eq:degree} is $a$; if $b_r=1$, it is $2r-a$. Thus $d_{G_x}(j)=m$ if and only if $a=r$, independently of $b_r$. Equivalently all lower bits equal $1$, giving \eqref{eq:counter}. This is standard binary incrementation.
\end{proof}

\begin{theorem}[Exact labeled period]\label{thm:labeled}
For every $m\ge2$, the exact labeled period of $A_{2m}$ under $R=T_m$ is
\[
 \boxed{p_{\mathrm{lab}}(A_{2m})=2^{\lceil m/2\rceil}.}
\]
In particular, its preperiod is zero.
\end{theorem}
\begin{proof}
By Lemma \ref{lem:counter}, the $q$ active bits run through all $2^q$ states before returning to zero. Distinct active-bit states yield distinct labeled switched graphs: $A_{2m}^{S(x)}=A_{2m}^{S(y)}$ only if $S(x)\triangle S(y)$ is empty or all of $V$, whereas for every $m\ge2$ at least one coordinate is permanently zero. Indeed, a switch by a nonempty proper subset toggles every cross pair and cannot fix a labeled graph. Therefore the first labeled return occurs after $2^q$ steps.
\end{proof}

\begin{lemma}[Antiregular states in a paired switching class]\label{lem:iso}
For $m\ge2$, the switched graph $G_x$ is isomorphic to $A_{2m}$ if and only if $S(x)$ is one of
\[
 \varnothing,\quad V,\quad P_1,\quad V\setminus P_1.
\]
\end{lemma}
\begin{proof}
For $j\ge2$, \eqref{eq:degree} gives $2\le d_{G_x}(j)\le2m-2$, and the same bounds hold for the paired vertex. Since $A_{2m}$ has a degree-one vertex, $G_x\cong A_{2m}$ requires one member of $P_1$ to have degree one, hence $d_{G_x}(1)=1$ or $2m-1$. By \eqref{eq:degree}, this is equivalent to $x_1\oplus x_k=0$ for every $k\ge2$, or to $x_1\oplus x_k=1$ for every $k\ge2$. These yield exactly the four stated switching sets. Conversely, the empty and full sets do nothing. Switching by $P_1$ interchanges the roles of the two vertices of $P_1$ and produces a connected antiregular graph, necessarily isomorphic to $A_{2m}$ by uniqueness; its complementary set gives the same switch.
\end{proof}

\begin{theorem}[Period up to isomorphism]\label{thm:iso}
The orbit on isomorphism classes has preperiod zero. Its exact period, equivalently the least positive integer $t$ such that $R^t(A_{2m})\cong A_{2m}$ is
\[
 \boxed{
 p_{\cong}(A_{2m})=\begin{cases}
 1,&m=2,\\
 2^{(m-1)/2},&m\ge3\text{ odd},\\
 2^{m/2},&m\ge4\text{ even}.
 \end{cases}}
\]
\end{theorem}
\begin{proof}
In the binary counter of Lemma \ref{lem:counter}, $P_1$ is an active pair exactly when $m$ is odd. In that case it is the most significant bit, and the counter first reaches the state $S=P_1$ at time $2^{q-1}$. Lemma \ref{lem:iso} rules out earlier isomorphic states. When $m\ge4$ is even, $P_1$ is inactive, and the active set omits at least two pairs; neither $P_1$ nor its complement is reachable. Hence only the zero state returns to an isomorphic graph, at time $2^q$. For $m=2$, the nonzero state is $P_2=V\setminus P_1$, so the first iterate is already isomorphic to $A_4$.
\end{proof}

\subsection{Even-order examples}

For the even-order operator $R=T_m$ on $A_{2m}$, the preceding theorems give:
\begin{center}
\begin{tabular}{rrrr}
\toprule
$n$ & labeled period & isomorphism period & preperiod\\
\midrule
4&2&1&0\\
6&4&2&0\\
8&4&4&0\\
10&8&4&0\\
12&8&8&0\\
14&16&8&0\\
16&16&16&0\\
\bottomrule
\end{tabular}
\end{center}

\begin{figure}[!ht]
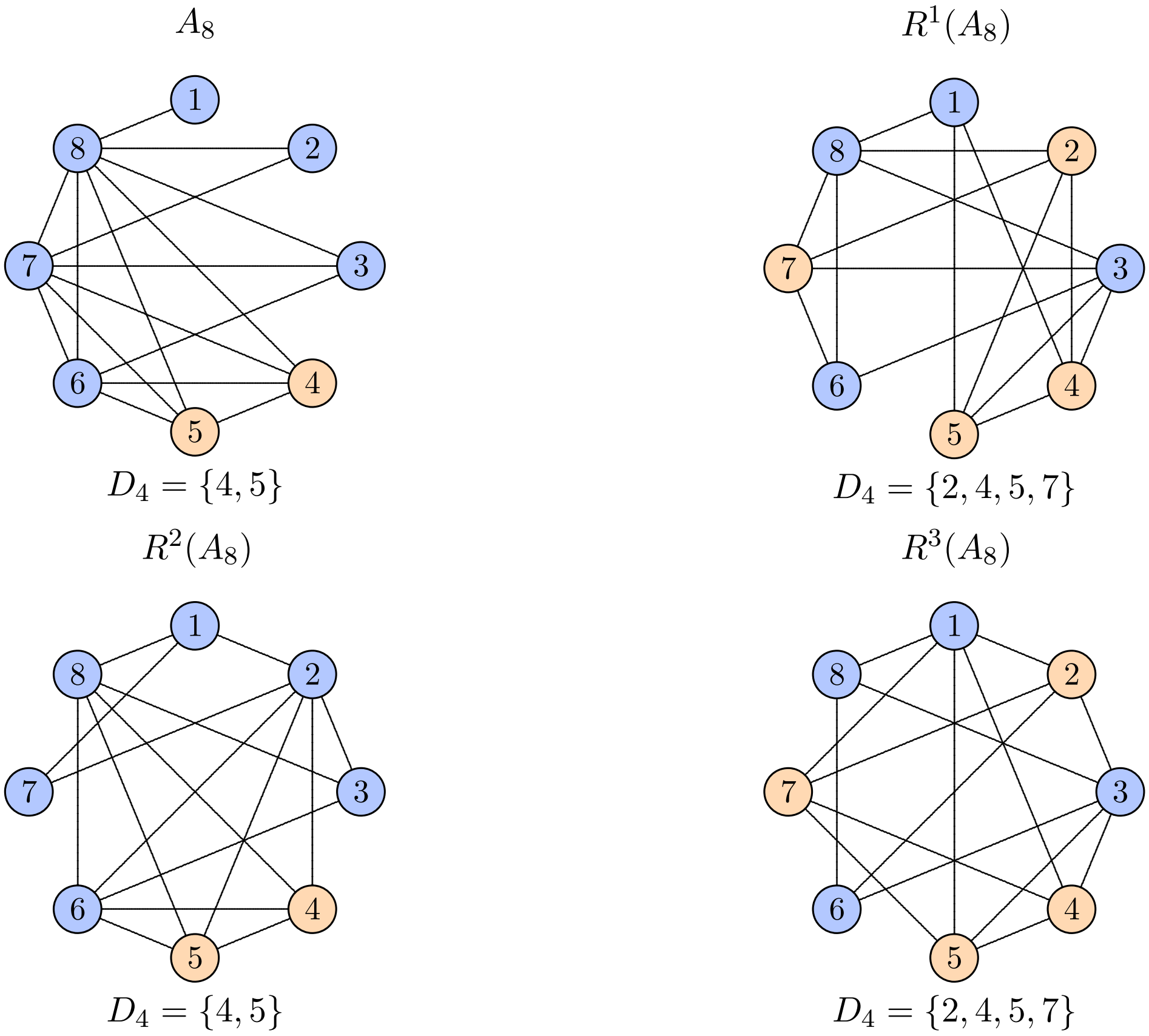
\centering
\begin{minipage}{.48\linewidth}\centering $A_{8}$\par
\setlength{\abovedisplayskip}{3pt}\setlength{\belowdisplayskip}{3pt}%
\setlength{\abovedisplayshortskip}{3pt}\setlength{\belowdisplayshortskip}{3pt}%
\[
\pic
\SetUnits[cm](1,1,1)
\VertexRadius 7.5pt
\PlotSize 3
\PlotColor{black}
\Edge(0.00000,1.81000)(-1.27986,1.27986)
\Edge(1.27986,1.27986)(-1.81000,-0.00000)
\Edge(1.27986,1.27986)(-1.27986,1.27986)
\Edge(1.81000,0.00000)(-1.27986,-1.27986)
\Edge(1.81000,0.00000)(-1.81000,-0.00000)
\Edge(1.81000,0.00000)(-1.27986,1.27986)
\Edge(1.27986,-1.27986)(0.00000,-1.81000)
\Edge(1.27986,-1.27986)(-1.27986,-1.27986)
\Edge(1.27986,-1.27986)(-1.81000,-0.00000)
\Edge(1.27986,-1.27986)(-1.27986,1.27986)
\Edge(0.00000,-1.81000)(-1.27986,-1.27986)
\Edge(0.00000,-1.81000)(-1.81000,-0.00000)
\Edge(0.00000,-1.81000)(-1.27986,1.27986)
\Edge(-1.27986,-1.27986)(-1.81000,-0.00000)
\Edge(-1.27986,-1.27986)(-1.27986,1.27986)
\Edge(-1.81000,-0.00000)(-1.27986,1.27986)
\ColoredVertex{blue}
\Vertex(0.00000,1.81000) (1.27986,1.27986) (1.81000,0.00000) (-1.27986,-1.27986) (-1.81000,-0.00000) (-1.27986,1.27986)
\ColoredVertex{orange}
\Vertex(1.27986,-1.27986) (0.00000,-1.81000)
\Align[c](\small 1)(0.00000,1.81000)
\Align[c](\small 2)(1.27986,1.27986)
\Align[c](\small 3)(1.81000,0.00000)
\Align[c](\small 4)(1.27986,-1.27986)
\Align[c](\small 5)(0.00000,-1.81000)
\Align[c](\small 6)(-1.27986,-1.27986)
\Align[c](\small 7)(-1.81000,-0.00000)
\Align[c](\small 8)(-1.27986,1.27986)
\cip
\]
\par $D_{4}=\{4,5\}$\end{minipage}\hfill
\begin{minipage}{.48\linewidth}\centering $R^{1}(A_{8})$\par
\setlength{\abovedisplayskip}{3pt}\setlength{\belowdisplayskip}{3pt}%
\setlength{\abovedisplayshortskip}{3pt}\setlength{\belowdisplayshortskip}{3pt}%
\[
\pic
\SetUnits[cm](1,1,1)
\VertexRadius 7.5pt
\PlotSize 3
\PlotColor{black}
\Edge(0.00000,1.81000)(1.27986,-1.27986)
\Edge(0.00000,1.81000)(0.00000,-1.81000)
\Edge(0.00000,1.81000)(-1.27986,1.27986)
\Edge(1.27986,1.27986)(1.27986,-1.27986)
\Edge(1.27986,1.27986)(0.00000,-1.81000)
\Edge(1.27986,1.27986)(-1.81000,-0.00000)
\Edge(1.27986,1.27986)(-1.27986,1.27986)
\Edge(1.81000,0.00000)(1.27986,-1.27986)
\Edge(1.81000,0.00000)(0.00000,-1.81000)
\Edge(1.81000,0.00000)(-1.27986,-1.27986)
\Edge(1.81000,0.00000)(-1.81000,-0.00000)
\Edge(1.81000,0.00000)(-1.27986,1.27986)
\Edge(1.27986,-1.27986)(0.00000,-1.81000)
\Edge(-1.27986,-1.27986)(-1.81000,-0.00000)
\Edge(-1.27986,-1.27986)(-1.27986,1.27986)
\Edge(-1.81000,-0.00000)(-1.27986,1.27986)
\ColoredVertex{blue}
\Vertex(0.00000,1.81000) (1.81000,0.00000) (-1.27986,-1.27986) (-1.27986,1.27986)
\ColoredVertex{orange}
\Vertex(1.27986,1.27986) (1.27986,-1.27986) (0.00000,-1.81000) (-1.81000,-0.00000)
\Align[c](\small 1)(0.00000,1.81000)
\Align[c](\small 2)(1.27986,1.27986)
\Align[c](\small 3)(1.81000,0.00000)
\Align[c](\small 4)(1.27986,-1.27986)
\Align[c](\small 5)(0.00000,-1.81000)
\Align[c](\small 6)(-1.27986,-1.27986)
\Align[c](\small 7)(-1.81000,-0.00000)
\Align[c](\small 8)(-1.27986,1.27986)
\cip
\]
\par $D_{4}=\{2,4,5,7\}$\end{minipage}\par\medskip
\begin{minipage}{.48\linewidth}\centering $R^{2}(A_{8})$\par
\setlength{\abovedisplayskip}{3pt}\setlength{\belowdisplayskip}{3pt}%
\setlength{\abovedisplayshortskip}{3pt}\setlength{\belowdisplayshortskip}{3pt}%
\[
\pic
\SetUnits[cm](1,1,1)
\VertexRadius 7.5pt
\PlotSize 3
\PlotColor{black}
\Edge(0.00000,1.81000)(1.27986,1.27986)
\Edge(0.00000,1.81000)(-1.81000,-0.00000)
\Edge(0.00000,1.81000)(-1.27986,1.27986)
\Edge(1.27986,1.27986)(1.81000,0.00000)
\Edge(1.27986,1.27986)(1.27986,-1.27986)
\Edge(1.27986,1.27986)(0.00000,-1.81000)
\Edge(1.27986,1.27986)(-1.27986,-1.27986)
\Edge(1.27986,1.27986)(-1.81000,-0.00000)
\Edge(1.81000,0.00000)(-1.27986,-1.27986)
\Edge(1.81000,0.00000)(-1.27986,1.27986)
\Edge(1.27986,-1.27986)(0.00000,-1.81000)
\Edge(1.27986,-1.27986)(-1.27986,-1.27986)
\Edge(1.27986,-1.27986)(-1.27986,1.27986)
\Edge(0.00000,-1.81000)(-1.27986,-1.27986)
\Edge(0.00000,-1.81000)(-1.27986,1.27986)
\Edge(-1.27986,-1.27986)(-1.27986,1.27986)
\ColoredVertex{blue}
\Vertex(0.00000,1.81000) (1.27986,1.27986) (1.81000,0.00000) (-1.27986,-1.27986) (-1.81000,-0.00000) (-1.27986,1.27986)
\ColoredVertex{orange}
\Vertex(1.27986,-1.27986) (0.00000,-1.81000)
\Align[c](\small 1)(0.00000,1.81000)
\Align[c](\small 2)(1.27986,1.27986)
\Align[c](\small 3)(1.81000,0.00000)
\Align[c](\small 4)(1.27986,-1.27986)
\Align[c](\small 5)(0.00000,-1.81000)
\Align[c](\small 6)(-1.27986,-1.27986)
\Align[c](\small 7)(-1.81000,-0.00000)
\Align[c](\small 8)(-1.27986,1.27986)
\cip
\]
\par $D_{4}=\{4,5\}$\end{minipage}\hfill
\begin{minipage}{.48\linewidth}\centering $R^{3}(A_{8})$\par
\setlength{\abovedisplayskip}{3pt}\setlength{\belowdisplayskip}{3pt}%
\setlength{\abovedisplayshortskip}{3pt}\setlength{\belowdisplayshortskip}{3pt}%
\[
\pic
\SetUnits[cm](1,1,1)
\VertexRadius 7.5pt
\PlotSize 3
\PlotColor{black}
\Edge(0.00000,1.81000)(1.27986,1.27986)
\Edge(0.00000,1.81000)(1.27986,-1.27986)
\Edge(0.00000,1.81000)(0.00000,-1.81000)
\Edge(0.00000,1.81000)(-1.81000,-0.00000)
\Edge(0.00000,1.81000)(-1.27986,1.27986)
\Edge(1.27986,1.27986)(1.81000,0.00000)
\Edge(1.27986,1.27986)(-1.27986,-1.27986)
\Edge(1.27986,1.27986)(-1.81000,-0.00000)
\Edge(1.81000,0.00000)(1.27986,-1.27986)
\Edge(1.81000,0.00000)(0.00000,-1.81000)
\Edge(1.81000,0.00000)(-1.27986,-1.27986)
\Edge(1.81000,0.00000)(-1.27986,1.27986)
\Edge(1.27986,-1.27986)(0.00000,-1.81000)
\Edge(1.27986,-1.27986)(-1.81000,-0.00000)
\Edge(0.00000,-1.81000)(-1.81000,-0.00000)
\Edge(-1.27986,-1.27986)(-1.27986,1.27986)
\ColoredVertex{blue}
\Vertex(0.00000,1.81000) (1.81000,0.00000) (-1.27986,-1.27986) (-1.27986,1.27986)
\ColoredVertex{orange}
\Vertex(1.27986,1.27986) (1.27986,-1.27986) (0.00000,-1.81000) (-1.81000,-0.00000)
\Align[c](\small 1)(0.00000,1.81000)
\Align[c](\small 2)(1.27986,1.27986)
\Align[c](\small 3)(1.81000,0.00000)
\Align[c](\small 4)(1.27986,-1.27986)
\Align[c](\small 5)(0.00000,-1.81000)
\Align[c](\small 6)(-1.27986,-1.27986)
\Align[c](\small 7)(-1.81000,-0.00000)
\Align[c](\small 8)(-1.27986,1.27986)
\cip
\]
\par $D_{4}=\{2,4,5,7\}$\end{minipage}
\caption{The four labeled states of $A_8$. The last switch returns to $A_8$. Orange vertices form the next switching set.}\label{fig:8}\end{figure}

Figure~\ref{fig:8} shows the two active bits for $m=4$.
\FloatBarrier
\section{Odd-order dynamics and exact stabilization times}\label{sec:odd-dynamics}
\begin{theorem}[Odd order]\label{thm:odd}
Let $n=2m+1$ with $m\ge2$, and put $H=R(A_n)$. Then
\[
 d_H(i)=\begin{cases}
 i+2,&1\le i\le m-1,\\
 m-1,&i=m,m+1,\\
 i-3,&m+2\le i\le2m+1.
 \end{cases}
\]
Consequently, $H$ is not antiregular.
\end{theorem}
\begin{proof}
The two vertices of degree $m$ in $A_n$ are $m,m+1$; they are nonadjacent. Every lower-indexed vertex is adjacent to neither, and every higher-indexed vertex is adjacent to both. Switching therefore increases each lower degree by two and decreases each higher degree by two. Each switching vertex has $m$ neighbors outside the two-element switching set, so its new degree is $(2m-1)-m=m-1$. The degree $m-1$ occurs at least three times: at $m,m+1,m+2$. Hence the result is not antiregular.
\end{proof}

\begin{corollary}
For connected antiregular graphs $A_n$ of order $n\ge4$, $R(A_n)$ is antiregular if and only if $n=4$.
\end{corollary}

\begin{proposition}[Edge change and fixed points]\label{prop:edge-loss}
Let $G$ have $2m+1$ vertices, let $S=D_m(G)$ and put $s=|S|$. Then
\[
 |E(R(G))|-|E(G)|=4|E(G[S])|-s(s-1).
\]
Furthermore $R(G)=G$ if and only if $S=\varnothing$ or $S=V(G)$.
\end{proposition}
\begin{proof}
The number of edges crossing the cut is $ms-2|E(G[S])|$. Substitute this into \eqref{eq:edge-change}. A switch changes every adjacency across its cut, so it fixes a labeled graph precisely when the cut has no vertex pairs, that is, when one side is empty.
\end{proof}
The edge-change expression has no universal negative sign. Accordingly, this identity alone does not prove convergence. At the first step from $A_{2m+1}$, the selected pair is independent and the edge count decreases by two, in agreement with Theorem~\ref{thm:odd}.

\subsection{Tracking the cumulative switch}
Write $n=2m+1$, $m\ge1$, and now put $P_i=\{i,n-i\}$ for $1\le i\le m$.
The members of each pair are nonadjacent, and $n$ is the unpaired universal vertex of $A_n$.

For comparison with the even case, let $C$ contain exactly the pairs with $x_i=1$ and include $n$ precisely when $\eta=1$, where $x_i,\eta\in\{0,1\}$. Put $H=A_n^C$ and $a_i=\sum_{j>i}(x_i\oplus x_j)$, summing over pair indices. Then
\begin{align*}
 d_H(i)&=i+2a_i-(x_i\oplus\eta),\\
 d_H(n-i)&=2m-i-2a_i-(x_i\oplus\eta),\\
 d_H(n)&=2m-2\sum_{i=1}^m(x_i\oplus\eta).
\end{align*}
Indeed, each earlier pair contributes one neighbor to each member of $P_i$. Each later pair initially contributes zero to $i$ and two to $n-i$, and these contributions exchange when the bits differ. A discrepancy with $\eta$ removes both edges to $n$.

Later switches can separate the members of a pair. We therefore use a test that applies to every subset.
 For a cumulative switching set $C$, let
\[
 f_C(v)=d_{A_n}(v)-m+|C|-2|N_{A_n}(v)\cap C|-\mathbf1_{v\in C}.
\]
\begin{lemma}[Degree test]
The degree of $v$ in $A_n^C$ is $m+(-1)^{\mathbf1_{v\in C}}f_C(v)$.
\end{lemma}
\begin{proof}
For $v\notin C$, toggling its incidences to $C$ gives the formula directly.
For $v\in C$, first toggle its incidences to $C\setminus\{v\}$, then complement all $2m$ incidences at $v$. The second operation changes the sign of the deviation from $m$.
\end{proof}

\begin{lemma}[Initial switching sets]\label{lem:initial-switches}
Put $q=\lceil m/2\rceil$, $J_t=\{m-2s:0\le s<t\}$ and $C_t=\bigcup_{i\in J_t}P_i$ for $0\le t\le q$. Then
$R^t(A_n)=A_n^{C_t}$, and for $t<q$ the next switching set is $P_{m-2t}$.
\end{lemma}
\begin{proof}
Write $a_i=|\{j\in J_t:j>i\}|$ and $e_i=\mathbf1_{i\in J_t}$. A low vertex $i$ sees just the high members $n-j$ with $j<i$, as well as $n$. A high vertex $n-i$ sees all other high vertices, the low vertices greater than $i$, and $n$. Thus
\[
 f_{C_t}(i)=i-m+2a_i+e_i,\quad
 f_{C_t}(n-i)=m-i-2a_i+e_i,\quad f_{C_t}(n)=m-2t.
\]
For $i\le m-2t$ the first two values are opposites and vanish exactly at equality. For $i=m-2s$ with $0\le s<t$ the values are $(1,1)$, and for positive $i=m-2s-1$ with $0\le s<t$ they are $(1,-1)$. This covers every pair. When $t<q$, $m-2t>0$, so only the asserted pair switches. Symmetric difference with this pair gives $C_{t+1}$, proving the induction from $C_0=\varnothing$.
\end{proof}

\begin{theorem}[Exact odd-order preperiod]\label{thm:stop}
For $n=2m+1\ge3$, the first labeled fixed point occurs at time
\[
 \mu(A_n)=\begin{cases}
 (m+1)/2 & m\text{ odd},\\
 m/2+2 & m\equiv2\pmod4,\\
 m/2+3 & m\equiv0\pmod4.
 \end{cases}
\]
\end{theorem}
\begin{proof}
Each of the first $q$ cuts is nonempty and proper, so each changes the labeled graph. At $t=q$ no pair contains a zero of $f_{C_q}$. If $m$ is odd, $f_{C_q}(n)=-1$ and the orbit stops.

Suppose $m=2r$. Now $q=r$ and only $n$ switches. Adding $n$ to $C_r$ subtracts one from every other test value because $n$ was universal in $A_n$. Its own value stays zero. Thus the next class is
\[
 B=[2r]\cup\{n-2j:1\le j\le r\}\cup\{n\}.
\]
It omits all $r$ high vertices of odd pair index. Switching this proper class leaves the cumulative set
$U=(C_r\cup\{n\})\triangle B=\{1,3,\ldots,2r-1\}$.

For any $r$-subset $W$ of $[2r]$, independence of the low vertices gives
\[
 f_W(i)=i-r-\mathbf1_{i\in W},\quad
 f_W(n-i)=3r-i-2|\{j\in W:j>i\}|,\quad f_W(n)=r.
\]
For $W=U$ the middle value is $r+(i\bmod 2)>0$. A low zero requires either $i=r\notin U$ or $i=r+1\in U$. Neither occurs for odd $r$, and both occur for even $r$. In the latter case the final proper switch replaces $r+1$ in $U$ by $r$. Both low zeros disappear. The high test values are unchanged except at $n-r$, where the count of larger indices falls by one and the test increases by two. No zero remains. Since every preceding cut was nonempty and proper, none of the preceding graphs was fixed. A deterministic orbit reaching a fixed point cannot repeat a state before reaching it, so these times are also the exact labeled preperiods.
\end{proof}

\begin{corollary}[Terminal graphs]
The terminal graph is $A_n^F$. For odd $m$, $F=C_q$. For $m=2r$, $F=U$ if $r$ is odd and $F=(U\setminus\{r+1\})\cup\{r\}$ if $r$ is even, where $U=\{1,3,\ldots,2r-1\}$.
\end{corollary}
\begin{proof}
These are the cumulative sets at the first empty degree class in Theorem~\ref{thm:stop}.
\end{proof}
\subsection{The number of distinct vertex degrees}
Let $\nu_t=\nu(R^t(A_n))$. The following result gives the complete sequence of these numbers for odd order, up to the first fixed graph.

\begin{corollary}[Distinct degrees in odd order]\label{cor:odd-distinct}
Let $n=2m+1\ge3$ and $q=\lceil m/2\rceil$.
\begin{enumerate}
\item If $m$ is odd and $m\ge3$, then
\[
 \nu_t=\begin{cases}
 2m-4t,&0\le t\le q-2,\\
 3,&t=q-1,\\
 2,&t=q.
 \end{cases}
\]
For $m=1$ the sequence is $2,1$.
\item If $m=2r$ with $r\ge1$, then
\[
 \nu_t=\begin{cases}
 4r-4t,&0\le t\le r-1,\\
 3,&t=r,\\
 2,&t=r+1,\\
 r+1,&t=r+2,\\
 r+2,&t=r+3\text{ and }r\text{ is even}.
 \end{cases}
\]
The final term occurs only for even $r$.
\end{enumerate}
Consequently, for $n\equiv3\pmod4$ the number of distinct degrees decreases strictly until stabilization. For $n\equiv1\pmod4$, $n\ge9$, it decreases initially but later increases. For $n=5$ the sequence is $4,3,2,2$.
\end{corollary}
\begin{proof}
Use the notation $C_t,J_t,P_i$ of Lemma~\ref{lem:initial-switches}. For $0\le t\le q$ and $1\le i\le m-2t$, the two degrees on $P_i$ are $i+2t$ and $2m-i-2t$. Thus if $h=m-2t\ge1$, these pairs contribute every integer between $m-h+1$ and $m+h-1$. For $i\in J_t$ the two degrees are both $m-1$, by the degree test. For the remaining positive indices $i>h$, the two degrees are $m-1$ and $m+1$. Vertex $n$ has degree $2m-2t=m+h$.

If $h\ge2$, all degrees from the pairs above $h$ already lie in the indicated interval, and vertex $n$ contributes one further degree. Hence $\nu_t=2h=2m-4t$. If $m\ge3$ is odd, then at $t=q-1$ we have $h=1$, and the degrees present are $m-1,m,m+1$. At $t=q$, all pair degrees lie in $\{m-1,m+1\}$ and vertex $n$ has degree $m-1$; both values occur. For $m=1$, the graph $A_3$ switches to the empty graph, giving the stated exception.

If $m=2r$, then at $t=r$ all pair degrees belong to $\{m-1,m+1\}$, both occur, and vertex $n$ has degree $m$. Thus $\nu_r=3$. The next switch is $\{n\}$. The vertices in $C_r$ all have degree $m-1$ and are nonadjacent to $n$, so their degrees increase to $m$. Each pair outside $C_r$ has degrees $m-1$ and $m+1$, and both vertices are adjacent to $n$, so their degrees decrease to $m-2$ and $m$. Vertex $n$ still has degree $m$. Hence $\nu_{r+1}=2$.

By the proof of Theorem~\ref{thm:stop}, $R^{r+2}(A_n)=A_n^U$, where $U=\{1,3,\ldots,2r-1\}$. Its low vertices $i\in[2r]$ have degrees
\[
 d(i)=\begin{cases}
 3r+1-i,&i\text{ odd},\\
 r+i,&i\text{ even}.
 \end{cases}
\]
They contribute the $r$ distinct degrees $r+2,r+4,\ldots,3r$. The high vertices have degrees $3r$ or $3r+1$, and vertex $n$ has degree $3r$. Thus $\nu_{r+2}=r+1$. If $r$ is odd, this is the fixed graph. If $r$ is even, the final switch replaces $r+1$ in $U$ by $r$. The two low vertices of degree $2r$ now have degree $2r+1$, with all other low degrees unchanged. The high vertex $n-r$ changes from degree $3r$ to $3r+2$, with all other high degrees unchanged. The degree of vertex $n$ is still $3r$. Therefore the number of distinct low degrees remains $r$, and the high degrees together with vertex $n$ contribute two additional values, $3r+1$ and $3r+2$. Hence $\nu_{r+3}=r+2$.
\end{proof}

\begin{corollary}[Distinct degrees in even order]\label{cor:even-distinct}
If $n$ is even and $n\ge6$, the sequence $\nu_t$ is periodic and not monotone. If $n=2$ or $4$, it is constant.
\end{corollary}
\begin{proof}
For even $n\ge6$, Theorem~\ref{thm:even} gives at least four vertices of degree $n/2$ in $R(A_n)$, so $\nu_1<\nu_0=n-1$. By Theorem~\ref{thm:labeled}, the labeled orbit returns to $A_n$ after its exact period. Therefore at least one strict increase in $\nu_t$ occurs before that return or at the return itself. For $n=4$ every iterate is isomorphic to $A_4$ by Theorem~\ref{thm:iso}, and for $n=2$ the graph is fixed.
\end{proof}

For illustration, the following table lists the distinct-degree counts up to the first fixed graph in odd order and up to the first labeled return in the even examples.
\begin{center}
\begin{tabular}{rl}
\toprule
$n$ & Successive values of $\nu_t$\\
\midrule
5 & $4,3,2,2$\\
6 & $5,3,5,3,5$\\
7 & $6,3,2$\\
8 & $7,3,5,3,7$\\
9 & $8,4,3,2,3,4$\\
11 & $10,6,3,2$\\
13 & $12,8,4,3,2,4$\\
15 & $14,10,6,3,2$\\
19 & $18,14,10,6,3,2$\\
\bottomrule
\end{tabular}
\end{center}
In particular, the four graphs of Figure~\ref{fig:11} have $10,6,3,2$ distinct vertex degrees, respectively, so only the first graph is antiregular.

\subsection{Examples and computational verification}
\begin{figure}[!ht]
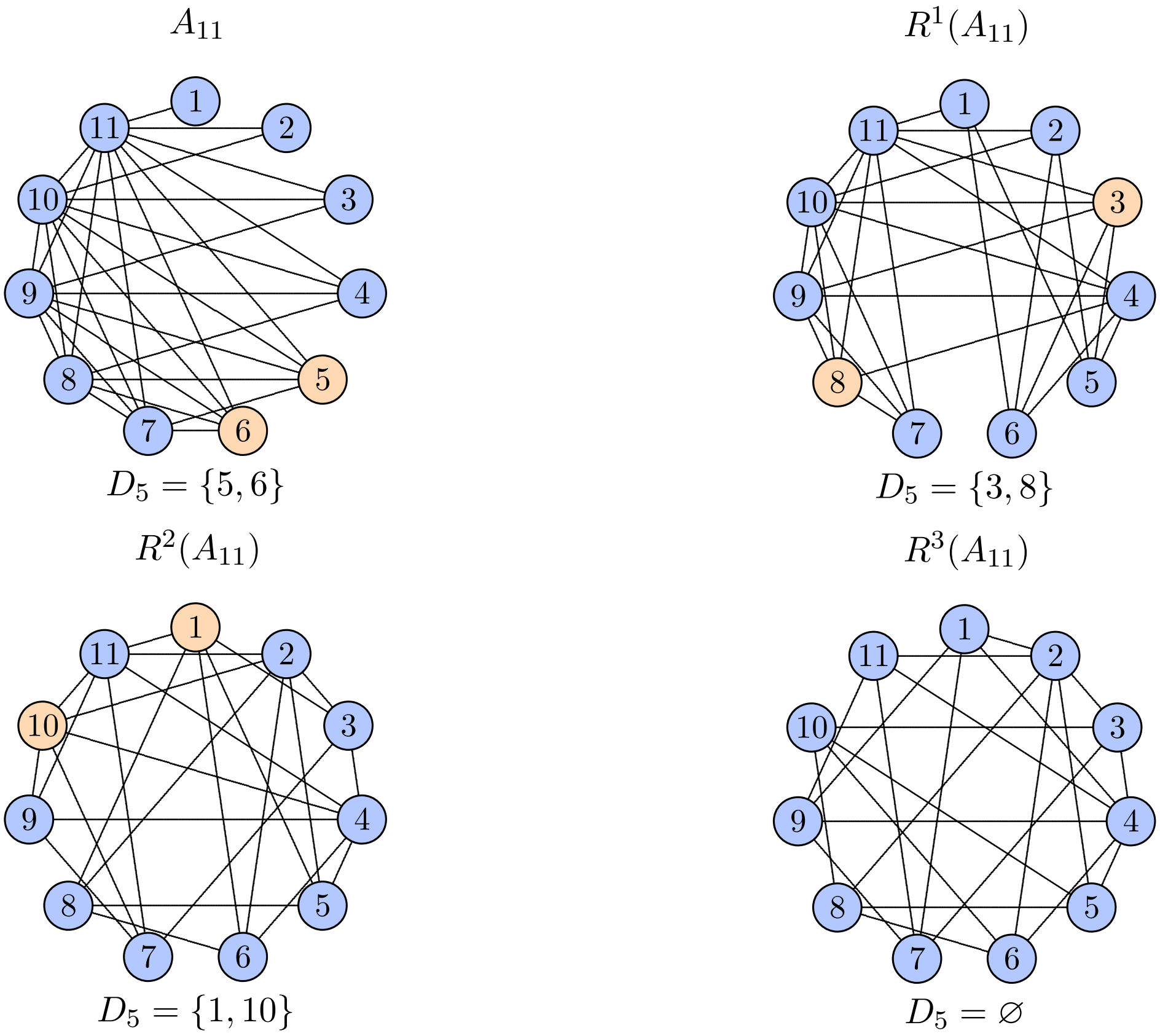
\centering
\begin{minipage}{.48\linewidth}\centering $A_{11}$\par
\setlength{\abovedisplayskip}{3pt}\setlength{\belowdisplayskip}{3pt}%
\setlength{\abovedisplayshortskip}{3pt}\setlength{\belowdisplayshortskip}{3pt}%
\[
\pic
\SetUnits[cm](1,1,1)
\VertexRadius 7.5pt
\PlotSize 3
\PlotColor{black}
\Edge(0.00000,1.81000)(-0.97856,1.52267)
\Edge(0.97856,1.52267)(-1.64643,0.75190)
\Edge(0.97856,1.52267)(-0.97856,1.52267)
\Edge(1.64643,0.75190)(-1.79158,-0.25759)
\Edge(1.64643,0.75190)(-1.64643,0.75190)
\Edge(1.64643,0.75190)(-0.97856,1.52267)
\Edge(1.79158,-0.25759)(-1.36791,-1.18530)
\Edge(1.79158,-0.25759)(-1.79158,-0.25759)
\Edge(1.79158,-0.25759)(-1.64643,0.75190)
\Edge(1.79158,-0.25759)(-0.97856,1.52267)
\Edge(1.36791,-1.18530)(-0.50994,-1.73668)
\Edge(1.36791,-1.18530)(-1.36791,-1.18530)
\Edge(1.36791,-1.18530)(-1.79158,-0.25759)
\Edge(1.36791,-1.18530)(-1.64643,0.75190)
\Edge(1.36791,-1.18530)(-0.97856,1.52267)
\Edge(0.50994,-1.73668)(-0.50994,-1.73668)
\Edge(0.50994,-1.73668)(-1.36791,-1.18530)
\Edge(0.50994,-1.73668)(-1.79158,-0.25759)
\Edge(0.50994,-1.73668)(-1.64643,0.75190)
\Edge(0.50994,-1.73668)(-0.97856,1.52267)
\Edge(-0.50994,-1.73668)(-1.36791,-1.18530)
\Edge(-0.50994,-1.73668)(-1.79158,-0.25759)
\Edge(-0.50994,-1.73668)(-1.64643,0.75190)
\Edge(-0.50994,-1.73668)(-0.97856,1.52267)
\Edge(-1.36791,-1.18530)(-1.79158,-0.25759)
\Edge(-1.36791,-1.18530)(-1.64643,0.75190)
\Edge(-1.36791,-1.18530)(-0.97856,1.52267)
\Edge(-1.79158,-0.25759)(-1.64643,0.75190)
\Edge(-1.79158,-0.25759)(-0.97856,1.52267)
\Edge(-1.64643,0.75190)(-0.97856,1.52267)
\ColoredVertex{blue}
\Vertex(0.00000,1.81000) (0.97856,1.52267) (1.64643,0.75190) (1.79158,-0.25759) (-0.50994,-1.73668) (-1.36791,-1.18530) (-1.79158,-0.25759) (-1.64643,0.75190) (-0.97856,1.52267)
\ColoredVertex{orange}
\Vertex(1.36791,-1.18530) (0.50994,-1.73668)
\Align[c](\small 1)(0.00000,1.81000)
\Align[c](\small 2)(0.97856,1.52267)
\Align[c](\small 3)(1.64643,0.75190)
\Align[c](\small 4)(1.79158,-0.25759)
\Align[c](\small 5)(1.36791,-1.18530)
\Align[c](\small 6)(0.50994,-1.73668)
\Align[c](\small 7)(-0.50994,-1.73668)
\Align[c](\small 8)(-1.36791,-1.18530)
\Align[c](\small 9)(-1.79158,-0.25759)
\Align[c](\small 10)(-1.64643,0.75190)
\Align[c](\small 11)(-0.97856,1.52267)
\cip
\]
\par $D_{5}=\{5,6\}$\end{minipage}\hfill
\begin{minipage}{.48\linewidth}\centering $R^{1}(A_{11})$\par
\setlength{\abovedisplayskip}{3pt}\setlength{\belowdisplayskip}{3pt}%
\setlength{\abovedisplayshortskip}{3pt}\setlength{\belowdisplayshortskip}{3pt}%
\[
\pic
\SetUnits[cm](1,1,1)
\VertexRadius 7.5pt
\PlotSize 3
\PlotColor{black}
\Edge(0.00000,1.81000)(1.36791,-1.18530)
\Edge(0.00000,1.81000)(0.50994,-1.73668)
\Edge(0.00000,1.81000)(-0.97856,1.52267)
\Edge(0.97856,1.52267)(1.36791,-1.18530)
\Edge(0.97856,1.52267)(0.50994,-1.73668)
\Edge(0.97856,1.52267)(-1.64643,0.75190)
\Edge(0.97856,1.52267)(-0.97856,1.52267)
\Edge(1.64643,0.75190)(1.36791,-1.18530)
\Edge(1.64643,0.75190)(0.50994,-1.73668)
\Edge(1.64643,0.75190)(-1.79158,-0.25759)
\Edge(1.64643,0.75190)(-1.64643,0.75190)
\Edge(1.64643,0.75190)(-0.97856,1.52267)
\Edge(1.79158,-0.25759)(1.36791,-1.18530)
\Edge(1.79158,-0.25759)(0.50994,-1.73668)
\Edge(1.79158,-0.25759)(-1.36791,-1.18530)
\Edge(1.79158,-0.25759)(-1.79158,-0.25759)
\Edge(1.79158,-0.25759)(-1.64643,0.75190)
\Edge(1.79158,-0.25759)(-0.97856,1.52267)
\Edge(-0.50994,-1.73668)(-1.36791,-1.18530)
\Edge(-0.50994,-1.73668)(-1.79158,-0.25759)
\Edge(-0.50994,-1.73668)(-1.64643,0.75190)
\Edge(-0.50994,-1.73668)(-0.97856,1.52267)
\Edge(-1.36791,-1.18530)(-1.79158,-0.25759)
\Edge(-1.36791,-1.18530)(-1.64643,0.75190)
\Edge(-1.36791,-1.18530)(-0.97856,1.52267)
\Edge(-1.79158,-0.25759)(-1.64643,0.75190)
\Edge(-1.79158,-0.25759)(-0.97856,1.52267)
\Edge(-1.64643,0.75190)(-0.97856,1.52267)
\ColoredVertex{blue}
\Vertex(0.00000,1.81000) (0.97856,1.52267) (1.79158,-0.25759) (1.36791,-1.18530) (0.50994,-1.73668) (-0.50994,-1.73668) (-1.79158,-0.25759) (-1.64643,0.75190) (-0.97856,1.52267)
\ColoredVertex{orange}
\Vertex(1.64643,0.75190) (-1.36791,-1.18530)
\Align[c](\small 1)(0.00000,1.81000)
\Align[c](\small 2)(0.97856,1.52267)
\Align[c](\small 3)(1.64643,0.75190)
\Align[c](\small 4)(1.79158,-0.25759)
\Align[c](\small 5)(1.36791,-1.18530)
\Align[c](\small 6)(0.50994,-1.73668)
\Align[c](\small 7)(-0.50994,-1.73668)
\Align[c](\small 8)(-1.36791,-1.18530)
\Align[c](\small 9)(-1.79158,-0.25759)
\Align[c](\small 10)(-1.64643,0.75190)
\Align[c](\small 11)(-0.97856,1.52267)
\cip
\]
\par $D_{5}=\{3,8\}$\end{minipage}\par\medskip
\begin{minipage}{.48\linewidth}\centering $R^{2}(A_{11})$\par
\setlength{\abovedisplayskip}{3pt}\setlength{\belowdisplayskip}{3pt}%
\setlength{\abovedisplayshortskip}{3pt}\setlength{\belowdisplayshortskip}{3pt}%
\[
\pic
\SetUnits[cm](1,1,1)
\VertexRadius 7.5pt
\PlotSize 3
\PlotColor{black}
\Edge(0.00000,1.81000)(1.64643,0.75190)
\Edge(0.00000,1.81000)(1.36791,-1.18530)
\Edge(0.00000,1.81000)(0.50994,-1.73668)
\Edge(0.00000,1.81000)(-1.36791,-1.18530)
\Edge(0.00000,1.81000)(-0.97856,1.52267)
\Edge(0.97856,1.52267)(1.64643,0.75190)
\Edge(0.97856,1.52267)(1.36791,-1.18530)
\Edge(0.97856,1.52267)(0.50994,-1.73668)
\Edge(0.97856,1.52267)(-1.36791,-1.18530)
\Edge(0.97856,1.52267)(-1.64643,0.75190)
\Edge(0.97856,1.52267)(-0.97856,1.52267)
\Edge(1.64643,0.75190)(1.79158,-0.25759)
\Edge(1.64643,0.75190)(-0.50994,-1.73668)
\Edge(1.79158,-0.25759)(1.36791,-1.18530)
\Edge(1.79158,-0.25759)(0.50994,-1.73668)
\Edge(1.79158,-0.25759)(-1.79158,-0.25759)
\Edge(1.79158,-0.25759)(-1.64643,0.75190)
\Edge(1.79158,-0.25759)(-0.97856,1.52267)
\Edge(1.36791,-1.18530)(-1.36791,-1.18530)
\Edge(0.50994,-1.73668)(-1.36791,-1.18530)
\Edge(-0.50994,-1.73668)(-1.79158,-0.25759)
\Edge(-0.50994,-1.73668)(-1.64643,0.75190)
\Edge(-0.50994,-1.73668)(-0.97856,1.52267)
\Edge(-1.79158,-0.25759)(-1.64643,0.75190)
\Edge(-1.79158,-0.25759)(-0.97856,1.52267)
\Edge(-1.64643,0.75190)(-0.97856,1.52267)
\ColoredVertex{blue}
\Vertex(0.97856,1.52267) (1.64643,0.75190) (1.79158,-0.25759) (1.36791,-1.18530) (0.50994,-1.73668) (-0.50994,-1.73668) (-1.36791,-1.18530) (-1.79158,-0.25759) (-0.97856,1.52267)
\ColoredVertex{orange}
\Vertex(0.00000,1.81000) (-1.64643,0.75190)
\Align[c](\small 1)(0.00000,1.81000)
\Align[c](\small 2)(0.97856,1.52267)
\Align[c](\small 3)(1.64643,0.75190)
\Align[c](\small 4)(1.79158,-0.25759)
\Align[c](\small 5)(1.36791,-1.18530)
\Align[c](\small 6)(0.50994,-1.73668)
\Align[c](\small 7)(-0.50994,-1.73668)
\Align[c](\small 8)(-1.36791,-1.18530)
\Align[c](\small 9)(-1.79158,-0.25759)
\Align[c](\small 10)(-1.64643,0.75190)
\Align[c](\small 11)(-0.97856,1.52267)
\cip
\]
\par $D_{5}=\{1,10\}$\end{minipage}\hfill
\begin{minipage}{.48\linewidth}\centering $R^{3}(A_{11})$\par
\setlength{\abovedisplayskip}{3pt}\setlength{\belowdisplayskip}{3pt}%
\setlength{\abovedisplayshortskip}{3pt}\setlength{\belowdisplayshortskip}{3pt}%
\[
\pic
\SetUnits[cm](1,1,1)
\VertexRadius 7.5pt
\PlotSize 3
\PlotColor{black}
\Edge(0.00000,1.81000)(0.97856,1.52267)
\Edge(0.00000,1.81000)(1.79158,-0.25759)
\Edge(0.00000,1.81000)(-0.50994,-1.73668)
\Edge(0.00000,1.81000)(-1.79158,-0.25759)
\Edge(0.97856,1.52267)(1.64643,0.75190)
\Edge(0.97856,1.52267)(1.36791,-1.18530)
\Edge(0.97856,1.52267)(0.50994,-1.73668)
\Edge(0.97856,1.52267)(-1.36791,-1.18530)
\Edge(0.97856,1.52267)(-0.97856,1.52267)
\Edge(1.64643,0.75190)(1.79158,-0.25759)
\Edge(1.64643,0.75190)(-0.50994,-1.73668)
\Edge(1.64643,0.75190)(-1.64643,0.75190)
\Edge(1.79158,-0.25759)(1.36791,-1.18530)
\Edge(1.79158,-0.25759)(0.50994,-1.73668)
\Edge(1.79158,-0.25759)(-1.79158,-0.25759)
\Edge(1.79158,-0.25759)(-0.97856,1.52267)
\Edge(1.36791,-1.18530)(-1.36791,-1.18530)
\Edge(1.36791,-1.18530)(-1.64643,0.75190)
\Edge(0.50994,-1.73668)(-1.36791,-1.18530)
\Edge(0.50994,-1.73668)(-1.64643,0.75190)
\Edge(-0.50994,-1.73668)(-1.79158,-0.25759)
\Edge(-0.50994,-1.73668)(-0.97856,1.52267)
\Edge(-1.36791,-1.18530)(-1.64643,0.75190)
\Edge(-1.79158,-0.25759)(-0.97856,1.52267)
\ColoredVertex{blue}
\Vertex(0.00000,1.81000) (0.97856,1.52267) (1.64643,0.75190) (1.79158,-0.25759) (1.36791,-1.18530) (0.50994,-1.73668) (-0.50994,-1.73668) (-1.36791,-1.18530) (-1.79158,-0.25759) (-1.64643,0.75190) (-0.97856,1.52267)
\Align[c](\small 1)(0.00000,1.81000)
\Align[c](\small 2)(0.97856,1.52267)
\Align[c](\small 3)(1.64643,0.75190)
\Align[c](\small 4)(1.79158,-0.25759)
\Align[c](\small 5)(1.36791,-1.18530)
\Align[c](\small 6)(0.50994,-1.73668)
\Align[c](\small 7)(-0.50994,-1.73668)
\Align[c](\small 8)(-1.36791,-1.18530)
\Align[c](\small 9)(-1.79158,-0.25759)
\Align[c](\small 10)(-1.64643,0.75190)
\Align[c](\small 11)(-0.97856,1.52267)
\cip
\]
\par $D_{5}=\varnothing$\end{minipage}
\caption{The orbit of $A_{11}$. The fourth panel is fixed. Orange vertices form the next switching set.}\label{fig:11}\end{figure}

Theorem~\ref{thm:stop} gives the following first fixed-point times.
\begin{center}
\begin{tabular}{r*{10}{r}}
\toprule
$n$&3&5&7&9&11&13&15&17&19&21\\
\midrule
$\mu(A_n)$&1&3&2&5&3&5&4&7&5&7\\
\bottomrule
\end{tabular}
\end{center}
For example, $A_9$ requires five switches:
\[
 \{4,5\},\quad\{2,7\},\quad\{9\},\quad\{1,2,3,4,5,7,9\},\quad\{2,3\}.
\]
For $A_{11}$ the switches are $\{5,6\}$, $\{3,8\}$ and $\{1,10\}$. The degree-five class is then empty (Figure~\ref{fig:11}).

As a check, we formed the adjacency rows directly from \eqref{eq:adj}, determined the full degree class before each update, and toggled the crossing entries simultaneously. The first labeled and isomorphic returns agreed with the formulas for even orders from 4 through 48. The first fixed times and terminal graphs agreed for odd orders from 3 through 501. The successive distinct-degree counts in Corollary~\ref{cor:odd-distinct} were also verified for every odd order in that range.

\FloatBarrier
\section{Hamiltonian and Eulerian iterates}\label{sec:ham-euler}

The connected antiregular graph $A_n$ has a vertex of degree one, so it is neither Hamiltonian nor Eulerian. Put $G_t=R^t(A_n)$. We determine precisely which of the graphs $G_t$ have either of these properties. By an Eulerian graph we mean a connected graph all of whose vertices have even degree.

For use in the proofs, in both orders $2m$ and $2m+1$ write
\[
 u_i=i,\qquad v_i=2m+1-i,\qquad P_i=\{u_i,v_i\}\quad(1\le i\le m).
\]
In odd order there is also the unpaired vertex $w=2m+1$. Consider a cumulative switch consisting of complete pairs $P_i$ and let $x_i=1$ if $P_i$ is included and $x_i=0$ otherwise. The following observations follow directly from \eqref{eq:adj}. If $i<j$, exactly one member of $P_i$ is adjacent to both members of $P_j$: it is $v_i$ if $x_i=x_j$, and $u_i$ otherwise. The other member of $P_i$ is adjacent to neither. The edge $u_iv_i$ is present in even order and absent in odd order, independently of the switch. In odd order, if $w$ is not included in the cumulative switch, it is adjacent to both members of $P_i$ precisely when $x_i=0$.

\subsection{Hamiltonicity}
\begin{theorem}[Hamiltonicity in even order]\label{thm:ham-even}
For even $n\ge4$, the following statements are equivalent:
\begin{enumerate}
\item $G_t$ is Hamiltonian.
\item $G_t$ is not antiregular.
\item $t$ is not a multiple of $p_{\cong}(A_n)$.
\end{enumerate}
In particular, for even $n\ge6$ the Hamiltonian iterates are exactly those for which $2^{\lfloor n/4\rfloor}$ does not divide $t$. For $n=2,4$ there are no Hamiltonian iterates.
\end{theorem}
\begin{proof}
By Lemma~\ref{lem:counter}, each cumulative switch is a union of pairs. By Lemma~\ref{lem:iso}, $G_t\cong A_n$ if and only if $x_2,\ldots,x_m$ are all equal. Every antiregular graph is isomorphic to $A_n$ or its complement; here $G_t$ is connected, since every pair induces an edge and between every two distinct pairs there are two edges. Thus the antiregular members of the orbit are precisely the isomorphic returns to $A_n$, and none is Hamiltonian. The equivalence of statements 2 and 3 follows from Theorem~\ref{thm:iso}.

Suppose now that $x_2,\ldots,x_m$ are not all equal. Choose $j\ge3$ with $x_j\ne x_2$. Arrange the pairs in the cyclic order
\[
 P_1,P_2,\ldots,P_{j-1},P_m,P_{m-1},\ldots,P_j,P_1.
\]
We construct a Hamiltonian cycle in this order, traversing the edge $u_iv_i$ in each pair and using an edge between consecutive pairs. A neighbor of $P_i$ with larger index prescribes which of its two vertices must be used at that end of its internal edge; a neighbor with smaller index imposes no restriction on which vertex of $P_i$ is used. Except for $P_1$, each pair has at most one larger-indexed neighbor in the displayed cyclic order. The two such neighbors of $P_1$ are $P_2$ and $P_j$, and their differing bits prescribe different vertices of $P_1$. Hence the edges within the pairs can all be oriented consistently with the required connections. The result is a cycle containing every vertex exactly once. This proves statement 1. The assertions for $n\ge6$ and $n=4$ follow from Theorem~\ref{thm:iso}; $A_2$ is fixed and has no cycle.
\end{proof}

For the odd-order case, we first consider two kinds of alternating cumulative switches. For $\epsilon\in\{0,1\}$ define
\[
 B_m^\epsilon=A_{2m+1}^{\,\bigcup_{i\equiv\epsilon\ (\mathrm{mod}\ 2)} P_i},
\]
where the union is over $1\le i\le m$ and does not include $w$. Write $X$ for the vertices in the selected pairs and $Y$ for the remaining vertices (including $w$).

\begin{lemma}[Alternating paired switches]\label{lem:ham-alternating}
If $m\ge4$ is even, $B_m^0$ has a Hamiltonian cycle containing an edge within $X$ and an edge within $Y$. The same statement holds for $B_m^1$ for every $m\ge4$.
\end{lemma}
\begin{proof}
For the initial values, the following cycles, written in the canonical labels, satisfy the assertion:
\[
\begin{array}{c|l}
\text{Graph}&\text{Hamiltonian cycle}\\ \hline
 B_4^0 & 1,2,6,8,9,3,4,7,5,1\\
 B_4^1 & 1,2,6,8,3,4,7,9,5,1\\
 B_5^1 & 1,2,3,10,5,8,6,4,9,11,7,1 .
\end{array}
\]
Each cycle can be checked using the pair adjacency observations above.

For the induction, pass from $B_m^\epsilon$ to $B_{m+2}^\epsilon$ by inserting two pairs $P_1,P_2$ before the old pairs and increasing the indices of the latter by two. The graph induced by the old pairs and $w$ is unchanged up to the corresponding relabeling. Let $yx$ be an edge of the old Hamiltonian cycle with $y\in Y$ and $x\in X$. Such an edge exists, and $y\ne w$, since $w$ has no neighbors in $X$.

If $\epsilon=0$, then $P_1\subseteq Y$ and $P_2\subseteq X$. The vertex $v_1$ is adjacent to every old vertex in $Y$. Insert it into an old cycle edge within $Y$. Replace the edge $yx$ by the path
\[
 y,u_2,u_1,v_2,x.
\]
Here $u_2$ is adjacent to $y$, $u_1$ is adjacent to both members of $P_2$, and $v_2$ is adjacent to $x$. These two replacements insert all four new vertices and produce a Hamiltonian cycle containing edges within both $X$ and $Y$.

If $\epsilon=1$, then $P_1\subseteq X$ and $P_2\subseteq Y$. Insert $v_1$ into an old cycle edge within $X$, since it is adjacent to every old vertex in $X$. Replace $yx$ by
\[
 y,v_2,u_1,u_2,x.
\]
Again the required adjacencies follow from the pair rule, and the resulting cycle has edges within both $X$ and $Y$. This proves the lemma by induction.
\end{proof}

\begin{theorem}[Hamiltonicity in odd order]\label{thm:ham-odd}
For every odd $n\ge9$, the graph $G_t$ is Hamiltonian if and only if $t\ge1$. For $n=5$, it is Hamiltonian if and only if $t\ge3$. For $n=3,7$, no iterate is Hamiltonian.
\end{theorem}
\begin{proof}
Let $n=2m+1$ with $m\ge4$ and $q=\lceil m/2\rceil$ as in Lemma~\ref{lem:initial-switches}. First consider $1\le t\le q$.

For $t=1$, only $P_m$ is switched. A Hamiltonian cycle is obtained by taking, in succession,
\[
 u_1,u_m,u_2,v_m,\ 
 \underbrace{u_3,v_1,u_4,v_2,\ldots,u_{m-1},v_{m-3}}_{(u_j,v_{j-2})\text{ for }3\le j\le m-1},
 \ v_{m-2},v_{m-1},w,u_1.
\]
The middle portion is the indicated sequence of pairs, so for $m=4$ it consists only of $u_3,v_1$. The pair rule verifies every successive adjacency, including the closing edge.

Now let $2\le t\le q$ and put $h=m-2t$. If $h=-1$, the selected pairs have odd indices and $G_t=B_m^1$; the preceding lemma applies. Otherwise $h\ge0$. The selected pairs have indices $h+2,h+4,\ldots,m$. In particular, the subgraph on the pairs $P_{h+1},\ldots,P_m$ together with $w$ is isomorphic to $B_{2t}^0$. By Lemma~\ref{lem:ham-alternating} it has a Hamiltonian cycle with an edge $xx'$ within the selected vertices and an edge $wy$ incident with $w$. The latter has $y$ unselected.

For $h=0$, this is already the required cycle. For $h=1$, replace $xx'$ by $x,u_1,x'$ and $wy$ by $w,v_1,y$. Indeed $u_1$ is adjacent to every selected vertex, and $v_1$ is adjacent to every old unselected vertex. These replacements insert both vertices of $P_1$.

For $h\ge2$, delete the two edges $xx'$ and $wy$ from the old cycle, leaving two paths. Interchange $x$ and $x'$ if needed so that $x$ and $w$ are endpoints of different paths. Join the paths by inserting the two disjoint paths
\[
\begin{split}
 &x,u_1,w,\\
 &x',u_2,v_1,u_3,v_2,\ldots,u_h,v_{h-1},v_h,y .
\end{split}
\]
The first and second paths together contain every vertex of $P_1,\ldots,P_h$ exactly once. All the pairs with index at most $h$ are unselected, so $v_i$ is adjacent to both members of each later unselected pair, $u_i$ is adjacent to both members of each later selected pair, and $w$ is adjacent to each of these $2h$ outer vertices. Thus all the indicated edges exist. The replacements join the two old paths into a Hamiltonian cycle of $G_t$.

If $m$ is odd, $t=q$ is the fixed graph by Theorem~\ref{thm:stop}, so the proof for odd $m$ is complete. Suppose $m=2r$. At time $r+1$, the cumulative switching set is $C_r\cup\{w\}$, whose complement consists of the odd-indexed pairs. Hence $G_{r+1}=B_m^1$, Hamiltonian by Lemma~\ref{lem:ham-alternating}.

By Theorem~\ref{thm:stop}, all later iterates have cumulative switching sets $W\subseteq[m]$ of size $r$: first $W=\{1,3,\ldots,2r-1\}$, and, if $r$ is even, its modification obtained by replacing $r+1$ by $r$. The low vertices $[m]$ induce the complete bipartite graph with parts $W$ and $[m]\setminus W$, since they were independent in $A_n$. The remaining vertices, namely $v_1,\ldots,v_m,w$, induce a clique. Take an alternating Hamiltonian path of the low-vertex bipartite graph, from a vertex of $W$ to a vertex of $[m]\setminus W$. The former is adjacent to $v_m$ (its original nonadjacency has been switched), and the latter is adjacent to $w$ (its original adjacency is unchanged). A Hamiltonian path in the clique from $w$ to $v_m$ therefore completes a Hamiltonian cycle of the entire graph. This proves the assertion for $n\ge9$.

For the small orders, $A_3$ is switched to the edgeless graph, and both are non-Hamiltonian. For $A_5$, the first iterate still has a degree-one vertex and the second is $C_4\cup K_1$. The third, which is fixed, has the Hamiltonian cycle $1,2,5,4,3,1$. For $A_7$, the first iterate has two switched vertices of degree two, both adjacent exactly to $u_1,u_2$. A Hamiltonian cycle would be forced to contain all four edges of the resulting $4$-cycle, which cannot cover the remaining vertices. The second iterate, which is fixed, consists of the two $4$-cycles $1,2,7,5,1$ and $2,3,6,4,2$ sharing only vertex $2$. It has a cut vertex, so it is not Hamiltonian. Finally, $A_n$ itself has a vertex of degree one in all orders considered.
\end{proof}

\subsection{Eulerian properties}
\begin{theorem}[Eulerian iterates]\label{thm:euler}
No iterate of an even-order connected antiregular graph is Eulerian. For odd $n\ge7$, the first Eulerian iterate occurs at time $e(n)=\lceil n/4\rceil$. More precisely,
\[
 G_t\text{ is Eulerian}\quad\Longleftrightarrow\quad
 \begin{cases}
 t\ge e(n),&n\equiv3\pmod4,\\
 t=e(n),&n\equiv1\pmod4 .
 \end{cases}
\]
For $n=3,5$, none of the iterates is Eulerian.
\end{theorem}
\begin{proof}
For a graph $G$ of order $n$ and $S\subseteq V(G)$, toggling the incidences across the cut gives
\[
 d_{G^S}(v)\equiv d_G(v)+|S|+n\mathbf1_{v\in S}\pmod2.
\]
If $n$ is even and $S$ is a union of pairs, then $|S|$ is even, so every vertex retains its original degree parity. Lemma~\ref{lem:degree} shows that all the switches in the even-order orbit have this form. As $A_n$ has a vertex of degree one, Eulerian iterates are impossible.

Suppose $n=2m+1$ and put $O=\{v:d_{A_n}(v)\text{ is odd}\}$. By the same parity formula, all degrees in $A_n^C$ are even if and only if $C=O$ or $C=V(A_n)\setminus O$: for $|C|$ even, membership in $C$ must coincide with membership in $O$, and for $|C|$ odd it must be reversed. The handshaking lemma ensures that $|O|$ is even, so these two choices are consistent. In particular, there is exactly one labeled graph in the switching class of $A_n$ all of whose degrees are even (cf. \cite{GervacioDetablan2026}). By \eqref{eq:initial-degrees},
\[
 O=\bigcup_{\substack{1\le i\le m\\i\text{ odd}}}P_i.
\]
For odd $m$, Lemma~\ref{lem:initial-switches} gives the first cumulative set $O$ at $t=(m+1)/2=(n+1)/4$, and Theorem~\ref{thm:stop} shows that the graph is then fixed. For $m=2r$, the first cumulative set equal to $O$ or its complement occurs at $t=r+1=(n+3)/4$, namely $C_r\cup\{w\}=V(A_n)\setminus O$. The terminal graph occurs later and is different. No subsequent iterate can return to this graph, by the exact preperiod in Theorem~\ref{thm:stop}. Both first times are equal to $\lceil n/4\rceil$.

For $n\ge9$, Theorem~\ref{thm:ham-odd} shows that the all-even graph is Hamiltonian and hence connected; it is therefore Eulerian. For $n=7$, this graph consists of the two $4$-cycles sharing one vertex described in the proof of Theorem~\ref{thm:ham-odd}, and is connected with even degrees. For $n=3$ the all-even graph is edgeless, and for $n=5$ it is $C_4\cup K_1$. Neither is connected. This proves all assertions.
\end{proof}

In particular, for every odd $n\ge9$, a graph which is both Hamiltonian and Eulerian first occurs after exactly $\lceil n/4\rceil$ switches. No such graph occurs in the orbit of an even-order antiregular graph. The following table gives the first times for several small orders, where a dash denotes that the property is never attained.
\begin{center}
\begin{tabular}{rcc}
\toprule
$n$ & Hamiltonian & Eulerian\\
\midrule
3 & -- & --\\
4 & -- & --\\
5 & 3 & --\\
6 & 1 & --\\
7 & -- & 2\\
8 & 1 & --\\
9 & 1 & 3\\
11 & 1 & 3\\
13 & 1 & 4\\
15 & 1 & 4\\
17 & 1 & 5\\
\bottomrule
\end{tabular}
\end{center}

\begin{figure}[!htbp]
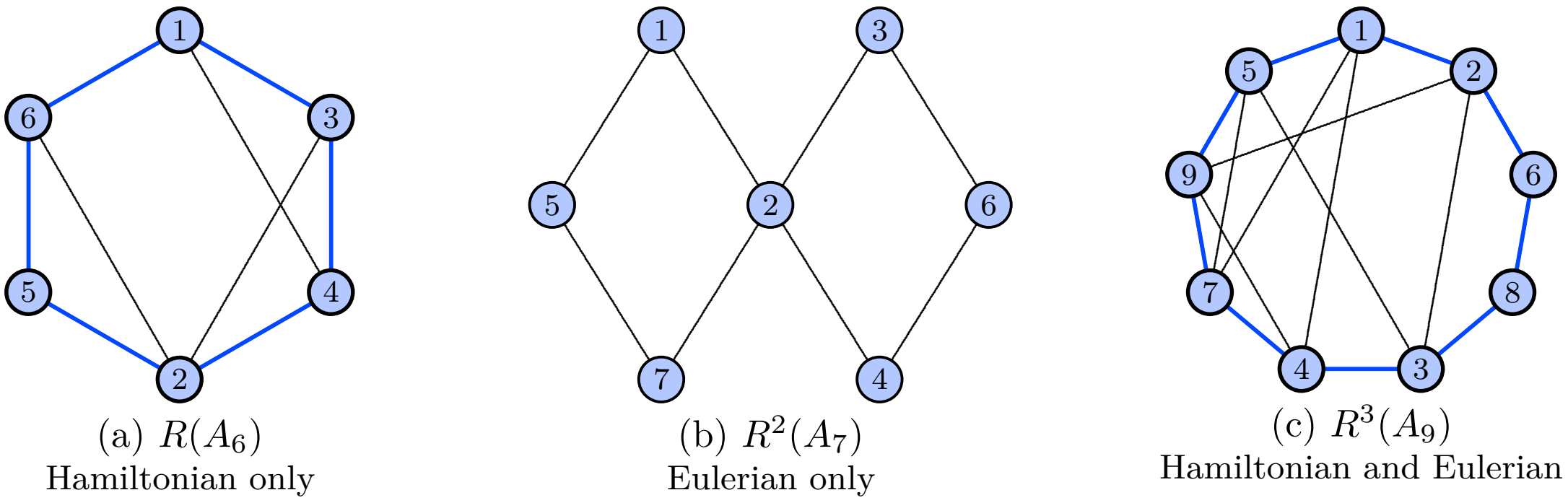

\centering
\setlength{\abovedisplayskip}{3pt}\setlength{\belowdisplayskip}{3pt}
\begin{minipage}[t]{0.32\linewidth}
\centering
\[
\pic
\SetUnits[cm](1,1,1)
\VertexRadius 6pt
\PlotSize 3
\PlotColor{black}
\Edge(0,1.600)(1.386,-0.800)
\Edge(0,-1.600)(1.386,0.800)
\Edge(0,-1.600)(-1.386,0.800)
\PlotSize 5
\PlotColor{blue}
\Edge(0,1.600)(1.386,0.800)
\Edge(1.386,0.800)(1.386,-0.800)
\Edge(1.386,-0.800)(0,-1.600)
\Edge(0,-1.600)(-1.386,-0.800)
\Edge(-1.386,-0.800)(-1.386,0.800)
\Edge(-1.386,0.800)(0,1.600)
\PlotColor{black}
\ColoredVertex{blue}
\Vertex(0,1.600) (0,-1.600) (1.386,0.800) (1.386,-0.800) (-1.386,-0.800) (-1.386,0.800)
\Align[c](\scriptsize 1)(0,1.600)
\Align[c](\scriptsize 2)(0,-1.600)
\Align[c](\scriptsize 3)(1.386,0.800)
\Align[c](\scriptsize 4)(1.386,-0.800)
\Align[c](\scriptsize 5)(-1.386,-0.800)
\Align[c](\scriptsize 6)(-1.386,0.800)
\cip
\]
\small (a) $R(A_6)$\\
\footnotesize Hamiltonian only
\end{minipage}
\hfill
\begin{minipage}[t]{0.32\linewidth}
\centering
\[
\pic
\SetUnits[cm](1,1,1)
\VertexRadius 6pt
\PlotSize 3
\PlotColor{black}
\Edge(-1.000,1.600)(0,0)
\Edge(0,0)(-1.000,-1.600)
\Edge(-1.000,-1.600)(-2.000,0)
\Edge(-2.000,0)(-1.000,1.600)
\Edge(0,0)(1.000,1.600)
\Edge(1.000,1.600)(2.000,0)
\Edge(2.000,0)(1.000,-1.600)
\Edge(1.000,-1.600)(0,0)
\PlotColor{black}
\ColoredVertex{blue}
\Vertex(-1.000,1.600) (0,0) (1.000,1.600) (1.000,-1.600) (-2.000,0) (2.000,0) (-1.000,-1.600)
\Align[c](\scriptsize 1)(-1.000,1.600)
\Align[c](\scriptsize 2)(0,0)
\Align[c](\scriptsize 3)(1.000,1.600)
\Align[c](\scriptsize 4)(1.000,-1.600)
\Align[c](\scriptsize 5)(-2.000,0)
\Align[c](\scriptsize 6)(2.000,0)
\Align[c](\scriptsize 7)(-1.000,-1.600)
\cip
\]
\small (b) $R^2(A_7)$\\
\footnotesize Eulerian only
\end{minipage}
\hfill
\begin{minipage}[t]{0.32\linewidth}
\centering
\[
\pic
\SetUnits[cm](1,1,1)
\VertexRadius 6pt
\PlotSize 3
\PlotColor{black}
\Edge(0,1.600)(-0.547,-1.504)
\Edge(0,1.600)(-1.386,-0.800)
\Edge(1.028,1.226)(0.547,-1.504)
\Edge(1.028,1.226)(-1.576,0.278)
\Edge(0.547,-1.504)(-1.028,1.226)
\Edge(-0.547,-1.504)(-1.576,0.278)
\Edge(-1.028,1.226)(-1.386,-0.800)
\PlotSize 5
\PlotColor{blue}
\Edge(0,1.600)(1.028,1.226)
\Edge(1.028,1.226)(1.576,0.278)
\Edge(1.576,0.278)(1.386,-0.800)
\Edge(1.386,-0.800)(0.547,-1.504)
\Edge(0.547,-1.504)(-0.547,-1.504)
\Edge(-0.547,-1.504)(-1.386,-0.800)
\Edge(-1.386,-0.800)(-1.576,0.278)
\Edge(-1.576,0.278)(-1.028,1.226)
\Edge(-1.028,1.226)(0,1.600)
\PlotColor{black}
\ColoredVertex{blue}
\Vertex(0,1.600) (1.028,1.226) (0.547,-1.504) (-0.547,-1.504) (-1.028,1.226) (1.576,0.278) (-1.386,-0.800) (1.386,-0.800) (-1.576,0.278)
\Align[c](\scriptsize 1)(0,1.600)
\Align[c](\scriptsize 2)(1.028,1.226)
\Align[c](\scriptsize 3)(0.547,-1.504)
\Align[c](\scriptsize 4)(-0.547,-1.504)
\Align[c](\scriptsize 5)(-1.028,1.226)
\Align[c](\scriptsize 6)(1.576,0.278)
\Align[c](\scriptsize 7)(-1.386,-0.800)
\Align[c](\scriptsize 8)(1.386,-0.800)
\Align[c](\scriptsize 9)(-1.576,0.278)
\cip
\]
\small (c) $R^3(A_9)$\\
\footnotesize Hamiltonian and Eulerian
\end{minipage}
\caption{Three iterates illustrating Hamiltonicity and the Eulerian property. The Hamiltonian cycles in (a) and (c) are drawn in blue; the two quadrangles in (b) share the cut vertex $2$.}
\label{fig:ham-euler}
\end{figure}

Figure~\ref{fig:ham-euler} illustrates three of the possibilities: an iterate which is Hamiltonian but not Eulerian, one which is Eulerian but not Hamiltonian, and one which has both properties.

\FloatBarrier
\section{Conclusions and further questions}
The results give a complete description of the periods and preperiods of the connected antiregular graphs under $R$, together with the switching sets that govern their evolution. In even order the binary counter explains exponential periods despite the fact that a switch with respect to any fixed subset is an involution. In odd order a different progression of the switching pairs leads to a fixed graph in linear time. The classification of self-switches describes all ways in which a single switch can preserve the isomorphism class, whether or not that switch arises in the iteration. In this family, the structure of the initial graph thus has a decisive effect on the long-term behavior of dynamic Seidel switching.

The Hamiltonian and Eulerian classifications further illustrate this structural distinction. Although the initial graph has a leaf, every non-antiregular iterate in even order is Hamiltonian, while in odd order at least nine every positive iterate is Hamiltonian. Even-order iterates preserve individual degree parities, excluding Eulerian graphs, whereas in odd order at least seven an Eulerian graph is attained at a precisely determined step.

The behavior of $\nu(G)$ further distinguishes the two odd-order cases. It decreases strictly until stabilization for $n\equiv3\pmod4$ but increases at a later step for $n\equiv1\pmod4$ and $n\ge9$; in even order it is periodic and nonmonotone for $n\ge6$.

One natural direction for further investigation is to replace the fixed degree $\lfloor n/2\rfloor$ by a rule that depends on the multiplicities of degrees in the current graph. For a graph $G$, put
\[
 S_Q(G)=\{v\in V(G): d_G(v)=d_G(u)\text{ for some }u\in V(G)\setminus\{v\}\},
 \qquad Q(G)=G^{S_Q(G)}.
\]
We call this \emph{repeated-degree switching}. This rule selects all vertices belonging to degree classes of size at least two. In particular, $Q(A_n)=R(A_n)$, so the two operators agree at the first step, although their subsequent switching sets can differ. Moreover, $Q(\overline G)=\overline{Q(G)}$, since complementation preserves equality of vertex degrees and commutes with switching. For graphs of order at least two, $S_Q(G)$ is nonempty. Since switching with respect to a nonempty proper subset changes every adjacency across the corresponding cut, $Q(G)=G$ if and only if every degree that occurs in $G$ occurs at least twice.

The following examples show the significance of this alternative. By Theorem~\ref{thm:even}, the degrees of $Q(A_8)=R(A_8)$, in canonical vertex order, are $(3,4,5,4,4,3,4,5)$. Every occurring degree is repeated, so $Q$ reaches a fixed graph after one step, whereas $R$ has labeled period four. In contrast, a direct calculation from \eqref{eq:adj} gives the successive degree lists of $Q(A_5)$ and $Q^2(A_5)$ as $(3,1,1,1,2)$ and $(2,1,1,1,3)$. In both lists the selected set is $\{2,3,4\}$. Since the same proper nonempty set is selected at both stages, $Q^3(A_5)=Q(A_5)\ne Q^2(A_5)$. Neither of these two graphs is $A_5$, as their degree lists show. Thus the orbit under $Q$ has labeled preperiod one and period two, whereas $R$ reaches a fixed graph. The two graphs in this labeled 2-cycle are isomorphic by interchanging vertices $1$ and $5$.

It would be of interest to determine for which orders $n$ the orbit of $A_n$ under $Q$ reaches a fixed graph, and to determine the periods and preperiods otherwise. Does a comparable structural distinction between even and odd orders arise for this rule?

Two further questions concern the original degree selectors. For a degree selector $T_k$ with $k$ independent of the order, which graph families can have periods growing exponentially with their order? More generally, which threshold graphs admit a binary-counter description of their dynamic switching, and which instead reach a fixed graph?
\section*{AI disclosure}
OpenAI's ChatGPT was used during the preparation of this manuscript to explore the switching dynamics, develop and check mathematical arguments and computations, and assist with the exposition and figures. Its contributions include the development and checking of the classifications of Hamiltonian and Eulerian iterates in Section~\ref{sec:ham-euler}, as well as assistance with the preceding results. The author retains responsibility for the mathematical content, originality, citations, and presentation of the paper.


\clearpage
\small\begin{thebibliography}{9}\setlength{\itemsep}{0pt}
\bibitem{Ali2020} A. Ali, A survey of antiregular graphs, \emph{Contributions to Mathematics} \textbf{1} (2020), 67--79. \href{https://doi.org/10.47443/cm.2020.0021}{doi:10.47443/cm.2020.0021}.
\bibitem{Antony2024} D. Antony, Y. Cao, S. Pal, and R. B. Sandeep, Switching classes: characterization and computation, in \emph{49th International Symposium on Mathematical Foundations of Computer Science (MFCS 2024)}, Leibniz International Proceedings in Informatics \textbf{306} (2024), 11:1--11:15. \href{https://doi.org/10.4230/LIPIcs.MFCS.2024.11}{doi:10.4230/LIPIcs.MFCS.2024.11}.
\bibitem{Gervacio2026} S. V. Gervacio, \emph{On identity Seidel switches}, preprint (2026), \href{https://arxiv.org/abs/2601.04530}{arXiv:2601.04530}.
\bibitem{Seidel1976} J. J. Seidel, A survey of two-graphs, in \emph{Atti del Convegno Internazionale sulle Teorie Combinatorie (Rome, 1973)}, Tomo I, Accademia Nazionale dei Lincei, Rome, 1976, pp. 481--511.
\bibitem{MahadevPeled1995} N. V. R. Mahadev and U. N. Peled, \emph{Threshold Graphs and Related Topics}, Annals of Discrete Mathematics, vol. 56, Elsevier, 1995.
\bibitem{ScirihaFarrugia2011} I. Sciriha and S. Farrugia, On the spectrum of threshold graphs, \emph{ISRN Discrete Mathematics} (2011), Article ID 108509, 21 pages. \href{https://doi.org/10.5402/2011/108509}{doi:10.5402/2011/108509}.
\bibitem{Jelinek2026} V. Jel\'{i}nek, E. Jel\'{i}nkov\'{a}, and J. Kratochv\'{i}l, On the hardness of switching to a small number of edges, \emph{Journal of Graph Theory} \textbf{113} (2026), 237--251. \href{https://doi.org/10.1002/jgt.70063}{doi:10.1002/jgt.70063}.
\bibitem{GervacioDetablan2026} S. V. Gervacio and J. D. S. Detablan, \emph{Dynamic Seidel Switching}, preprint (2026), \href{https://arxiv.org/abs/2612.27647}{arXiv:2612.27647}.
\bibitem{Jelinkova2011} E. Jel\'{i}nkov\'{a}, O. Such\'{y}, P. Hlin\v{e}n\'{y}, and J. Kratochv\'{i}l, Parameterized problems related to Seidel's switching, \emph{Discrete Mathematics \& Theoretical Computer Science} \textbf{13} (2011), 19--42. \href{https://doi.org/10.46298/dmtcs.542}{doi:10.46298/dmtcs.542}.
\end{thebibliography}
\end{document}